\documentclass{amsart}
\makeatletter
\@namedef{subjclassname@2020}{\textup{2020} Mathematics Subject Classification}
\makeatother
\usepackage[english]{babel}
\usepackage[T1]{fontenc}
\usepackage{lmodern}
\usepackage{amsthm,amssymb,amsfonts,mathtools,amsmath}
\usepackage{booktabs}
\usepackage[noadjust]{cite}
\usepackage{hyperref}
\hypersetup{colorlinks=true,linkcolor=blue,citecolor=blue,urlcolor=blue,
 linktocpage=true,pdftitle={Ozone groups and fixed algebras of graded Clifford algebras},
 pdfauthor={Andres Rubiano}}
\newtheorem{theorem}{Theorem}[section]
\newtheorem{lemma}[theorem]{Lemma}
\newtheorem{proposition}[theorem]{Proposition}
\newtheorem{corollary}[theorem]{Corollary}
\theoremstyle{definition}

\newtheorem{example}[theorem]{Example}
\numberwithin{equation}{section}

\newcommand{\kk}{\Bbbk}
\newcommand{\NN}{\mathbb N}
\newcommand{\ZZ}{\mathbb Z}
\DeclareMathOperator{\Oz}{Oz}
\DeclareMathOperator{\Aut}{Aut}
\DeclareMathOperator{\Frac}{Frac}
\DeclareMathOperator{\PIdeg}{PIdeg}
\DeclareMathOperator{\rank}{rank}

\DeclareMathOperator{\Spec}{Spec}
\DeclareMathOperator{\GL}{GL}

\DeclareMathOperator{\End}{End}
\newcommand{\paperhyphenation}{\hyphenation{ozone Clifford Clifford-algebras graded ungraded Veronese}}

\begin{document}
\paperhyphenation
\title[Ozone groups of graded Clifford algebras]
{Ozone groups and fixed algebras of graded Clifford algebras}
\author{Andr\'es Rubiano}
\address{Universidad Distrital Francisco Jos\'e de Caldas}
\curraddr{Campus Universitario, Bogot\'a, Colombia}
\email{aarubianos@udistrital.edu.co}
\date{}
\dedicatory{Dedicated to Luna}
\begin{abstract}
Over an algebraically closed field of characteristic zero, we determine
the full ozone group of a regular graded Clifford algebra from the
common centralizer of its defining quadratic forms. Every such algebra
satisfies a polynomial identity (PI).  Base-point
freeness makes this centralizer a product of copies of the ground field;
its primitive idempotents give an intrinsic orthogonal decomposition.
The ozone group consists of the independent block signs, subject in odd
dimension to one determinant condition.  The same decomposition determines
the fixed algebra, its complete affine center and its PI degree.
Every block partition is realized in dimension at least three.
Under regular one-parameter specialization the blocks can only refine,
and every such refinement occurs.  An explicit four-dimensional family
exhibits the resulting jump in the ozone group.
The resulting normal center covers are finite free in even dimension;
in odd dimension they are quasi-\'{e}tale and can be nonflat and
nonmonogenic, with explicit fibers.  We also compute
the centers, ozone groups and fixed algebras for scalar skew extensions
of even-dimensional graded Clifford algebras, including the coefficients
arising when parity is inner in the quotient division algebra.
\end{abstract}
\maketitle

% BEGIN Introduction.tex
\section{Introduction}

Let $A$ be an algebra over an algebraically closed field $\kk$ of
characteristic zero.  Its ozone group is the group of automorphisms
that fix the center pointwise,
\[
 \Oz(A)=\Aut_{Z(A)\text{-alg}}(A).
\]
These automorphisms preserve the central characters of $A$, but their
fixed algebra can contain more than the center.  Describing that fixed
algebra therefore asks for information beyond the automorphism group
itself.  In this paper we study both questions for regular graded
Clifford algebras and for a family of their graded skew extensions.

Chan, Gaddis, Won and Zhang introduced ozone groups in
\cite{CGWZ24,CGWZ25}.  They proved finiteness for noetherian
Artin--Schelter (AS) regular algebras satisfying a polynomial
identity (PI), and related the group order to the
central rank \cite[Theorem~E]{CGWZ25}.  Their skew-polynomial
characterization, together with the abelianness theorem of Liu, Wu
and Zhu \cite{LWZ26}, identifies the degree-one-generated algebras
for which the ozone fixed algebra equals the center.  The remaining
cases require a description of a possibly noncommutative fixed algebra
and of its own center.  The author's preprint on double Ore
extensions \cite{RubianoDO26} provides examples of this distinction,
including finite center covers that are not monogenic.  The present
arguments are independent of that preprint.
Recent computations for Calabi--Yau Ore families include the work
of Gaddis and Yee \cite{GY26} and the gcd-dependent classification
of G\'omez and Venegas \cite[Theorem~4.4]{GV26}.
The latter refines the earlier triviality assertion: the common divisor
of the root order and the shifted polynomial support distinguishes
trivial from nontrivial ozone groups. These are different Ore families;
the Clifford calculations below use their intrinsic orthogonal blocks.

Graded Clifford algebras are well suited to this problem because their
degree-two Clifford coefficients are central.  The base-point-free
criterion for ordinary Clifford regularity is due to Le Bruyn
\cite{LB95}; we use the formulation recalled in
\cite[Theorem~1.1]{CV10} and \cite[Theorem~1.1]{HM24}.
Cassidy and Vancliff introduced graded skew Clifford algebras in
\cite{CV10}; their corrigendum \cite{CV14} is essential for the
base-point-free condition in the skew setting.  The development of
these algebras and their geometry is surveyed in
\cite{Veerapen2017,Vancliff2021}.  Rubiano
\cite{RubianoSmooth26} studied differential smoothness for graded
Clifford algebras and for graded skew Clifford algebras satisfying
an explicit compatibility condition.  The present paper concerns
their central symmetries; its proofs use no differential-smoothness
assertion.
For ordinary graded Clifford algebras, the complete center and its
volume generator are already known from Hu and Mori
\cite[Theorem~3.18]{HM24}.  We use that description as background;
the object to be computed here is the full center-fixing group and
the structure that remains after taking its invariants.

Let $C$ be a regular graded Clifford algebra on an $n$-dimensional
degree-one space $V$, determined by a base-point-free system of
symmetric matrices $M_1,\ldots,M_n$.
Choose a nonsingular member $M_0$ of their span and set
\begin{equation}\label{eq:intro-centralizer}
 \mathcal E=\{S\in\End_\kk(V):
  S(M_0^{-1}M_a)=(M_0^{-1}M_a)S\text{ for every }a\}.
\end{equation}
The centralizer in \eqref{eq:intro-centralizer} is obtained by solving
linear equations.  We prove that base-point freeness forces
$\mathcal E\cong\kk^r$.  Its primitive idempotents give an intrinsic
finest simultaneous orthogonal decomposition
$V=V_1\perp\cdots\perp V_r$.  If $d_i=\dim V_i$, then
\begin{equation}\label{eq:intro-group}
 \Oz(C)=
 \begin{cases}
  \{\text{independent signs on the }V_i\}\cong C_2^r,
                              &n\text{ even},\\
  \{(\varepsilon_i):\prod_i\varepsilon_i^{d_i}=1\}
                  \cong C_2^{r-1},&n\text{ odd}.
 \end{cases}
\end{equation}
The proof treats all center-fixing automorphisms, including those not
assumed graded.  Every partition of $n$ is realized by such an algebra
when $n\geq3$, with a separate description in dimensions one and two.
In particular, the ozone group is generically trivial in odd dimension
and consists only of the parity automorphism in even dimension at
least four.  The three-dimensional trivial-group examples already
include Clifford Sklyanin algebras treated in \cite[Example~2.1 and
Theorem~2.11]{CGWZ25}.

Adjoint algebras are a standard tool for simultaneous isometries;
see Brooksbank and Wilson \cite{BW12}.
The correspondence between simultaneous orthogonal blocks and
idempotents of the quadratic center is developed by Fang, Huang and
Huang \cite[Theorem~2.4]{FHH26}.
Moreover, the elementary-two-group phenomenon for base-point-free
complex quadratic maps occurs in Gong and Stolovitch
\cite[Lemma~2.1]{GS16}.  Under base-point freeness, the relevant
centralizer becomes a reduced commutative algebra.  We use its
primitive blocks to determine the full ozone action and the fixed algebra
over the full polynomial coefficient ring, rather than only over a
fraction field.

Write $e=|\{i:d_i\text{ is even}\}|$ and $G=\Oz(C)$.
The block volumes generate $Z(C^G)$, with explicit quadratic
relations, and
\begin{equation}\label{eq:intro-degrees}
 [\Frac Z(C^G):\Frac Z(C)]=2^e,\ \PIdeg(C^G)=2^{(n-r-e)/2}.
\end{equation}
Thus the dimensions of the blocks determine information that the
abstract group in \eqref{eq:intro-group} does not retain.
In dimension four, the partitions $(3,1)$ and $(2,2)$ both give
$G\cong C_2^2$, whereas their fixed algebras have PI degrees two
and one, respectively.  We also give a flat family of regular
Clifford algebras in which the ozone group enlarges at one parameter
value; specialization of the generic fixed algebra then differs from
the full ozone fixed algebra of the special fiber.
More generally, over $\kk[[s]]$ the special canonical blocks refine
the generic ones, and the generic sign action extends and specializes
injectively.  Conversely, every prescribed refinement of block
partitions occurs in dimension at least three.

The affine center formulas give finite covers of the original center.
In even dimension these covers are free, and their trace discriminant
is a product of the block determinants with explicit exponents.
In odd dimension the original center is a sign quotient of the fixed
center.  If an even-dimensional block occurs, the fiber at the
homogeneous origin has length $2^{e+1}-1$, exceeding the generic
degree $2^e$.  This proves that the cover is neither flat there nor
generated by one element over the original center.

Finally, we consider scalar skew extensions
$A_q=B[z;\sigma_q]$, where $B$ is an even-dimensional regular
graded Clifford algebra and $\sigma_q(b)=q^{\deg b}b$ on
homogeneous elements.  They are regular graded skew Clifford
algebras, obtained as twists in the setting of
\cite{Zhang96,NV15}, and are PI exactly when $q$ is a root of
unity. For odd-order $q$, their centers and ozone groups already
follow from \cite[Lemma~1.14]{CGWZ25} and the ordinary block
classification. The additional Ore calculation concerns even-order
parameters: a power of the scalar automorphism is Clifford parity,
which becomes inner in the quotient division algebra. We retain its
intertwining coefficients in the full affine center and compute the
fixed algebra and its center in both parity cases.  This treats
a specified twist family; the central coefficient ring used for
ordinary Clifford algebras need not remain central in a general
graded skew Clifford algebra.

Section~\ref{sec:preliminaries} fixes the Clifford conventions and
recalls the center facts.  Section~\ref{sec:ordinary-structure}
gives the centralizer and ozone classification.
Sections~\ref{sec:determinants}--\ref{sec:cover} determine the reduced
determinants, fixed algebras and center covers.
Section~\ref{sec:specialization} characterizes the possible block
refinements under specialization.  The examples are
given in Section~\ref{sec:examples}, and the scalar skew extensions
are treated in Section~\ref{sec:scalar-skew}.

% END Introduction.tex

% BEGIN Preliminaries.tex
\section{Clifford Conventions and Central Quotients}\label{sec:preliminaries}

Throughout the paper, $\kk$ is an algebraically closed field of
characteristic zero.  All algebras are associative unital $\kk$-algebras,
and all automorphisms fix $\kk$ pointwise.  We write $C_m$ for a cyclic
group of order $m$ and $\mu_m\subseteq\kk^\times$ for the group of
$m$th roots of unity. We use $C_2^r$ consistently for elementary
abelian groups, and $\mathbb F_2^r$ for their additive parity-vector
spaces, where $\mathbb F_2=\ZZ/2\ZZ$.
The set $\NN$ includes zero.

Let $M_1,\ldots,M_n$ be symmetric $n\times n$ matrices over $\kk$.
Our graded Clifford algebra is the algebra
\begin{equation}\label{eq:Clifford-presentation}
 C=C(M_1,\ldots,M_n)
 =\frac{\kk\langle x_1,\ldots,x_n,y_1,\ldots,y_n\rangle}
 {\bigl(x_ix_j+x_jx_i-2\sum_{a=1}^n(M_a)_{ij}y_a,
             \ [y_a,x_i],\ [y_a,y_b]\bigr)},
\end{equation}
where $\deg x_i=1$ and $\deg y_a=2$.
The factor $2$ means that the Gram matrix of the Clifford form is
\begin{equation}\label{eq:Gram}
 M(\mathbf y)=\sum_{a=1}^n y_aM_a,
 \  R=\kk[y_1,\ldots,y_n],\  F=\Frac R.
\end{equation}
This differs from the anticommutator-matrix convention in
\cite{CV10,HM24} only by scaling the matrices.
The associated quadric system is \emph{base-point-free} if
\begin{equation}\label{eq:BPfree}
 v^{\mathsf t}M_av=0\ (1\leq a\leq n),\ v\in\kk^n
 \quad\Longrightarrow\quad v=0.
\end{equation}
For $n$ quadrics in $n$ variables, \eqref{eq:BPfree} already forces
the matrices $M_1,\ldots,M_n$ to be linearly independent. Indeed,
the homogeneous ideal of their quadrics has radical
$(X_1,\ldots,X_n)$ by the Nullstellensatz, hence height $n$.
If their span had dimension $m<n$, that ideal would have $m$
generators, contrary to Krull's height theorem
\cite[Tag~0BBZ, Lemma~10.60.12(1)]{Stacks}.
We call \eqref{eq:Clifford-presentation} \emph{regular} when
\eqref{eq:BPfree} holds.
By Le Bruyn's regularity criterion \cite{LB95}, in the formulation
recalled in \cite[Theorem~1.1]{CV10},
it is then a quadratic noetherian Artin--Schelter regular domain of
global dimension $n$, generated by $C_1$, with Hilbert series
$(1-t)^{-n}$.  In particular the degree-two generators in the
presentation are quadratic expressions in the $x_i$.

For comparison, a graded skew Clifford algebra has relations
$x_ix_j+\mu_{ij}x_jx_i=2\sum_a(M_a)_{ij}y_a$, where
$\mu_{ii}=1$, $\mu_{ij}\mu_{ji}=1$ and
$(M_a)_{ij}=\mu_{ij}(M_a)_{ji}$; the degree-two span of the $y_a$
contains a normalizing sequence of the required length
\cite[Definition~1.12]{CV10}.
We use the corrected framework of \cite{CV14}.
For a general skew quadric system, the absence of point modules alone
is insufficient for the corrected base-point-free condition.
Section~\ref{sec:scalar-skew} instead verifies its skew family by a
direct twist of a regular ordinary Clifford algebra.

We recall the Clifford PBW and center facts, with their normalization,
before applying them to ozone groups.  The center statement is
\cite[Theorem~3.18]{HM24}; the field-level Clifford and even-Clifford
center descriptions are classical, see \cite[Proposition~11.6 and
Example~13.5]{EKM08}.  The following proof also records the affine
intersection that will be needed for fixed centers.

\begin{lemma}\label{lem:PBW-center}
Let $\kk$ be an algebraically closed field of characteristic zero,
let $n\geq1$, and let $C=C(M_1,\ldots,M_n)$ be a regular graded
Clifford algebra in \eqref{eq:Clifford-presentation}.
Let $R,F,M(\mathbf y)$ be as in \eqref{eq:Gram}, and put $V=C_1$.
Then $C$ is a free $R$-module with basis
\begin{equation}\label{eq:PBW-basis}
 x_{i_1}\cdots x_{i_s},\ 
 0\leq s\leq n,\quad 1\leq i_1<\cdots<i_s\leq n.
\end{equation}
The matrix $M(\mathbf y)$ is nonsingular over $F$.
For any ordered $\kk$-basis $v_1,\ldots,v_n$ of $V$, let
\begin{equation}\label{eq:full-volume}
 \Omega=\frac1{n!}\sum_{\sigma\in S_n}
   \operatorname{sgn}(\sigma)v_{\sigma(1)}\cdots v_{\sigma(n)}.
\end{equation}
If $M_V(\mathbf y)$ is the Gram matrix in this basis, then
\begin{equation}\label{eq:volume-identities}
 \Omega^2=(-1)^{n(n-1)/2}\det M_V(\mathbf y),\ 
 \Omega v=(-1)^{n-1}v\Omega\quad(v\in V).
\end{equation}
Moreover,
\begin{equation}\label{eq:ordinary-center}
 Z(C)=\begin{cases}R&n\text{ even},\\R\oplus R\Omega&n\text{ odd}.
                 \end{cases}
\end{equation}
For $C_{\mathrm{ev}}=\bigoplus_{d\geq0}C_{2d}$, one has
\begin{equation}\label{eq:even-center}
 Z(C_{\mathrm{ev}})=
 \begin{cases}R\oplus R\Omega&n\text{ even},\\R&n\text{ odd}.
 \end{cases}
\end{equation}
In particular $C$ is finite over its center and
$\PIdeg(C)=2^{\lfloor n/2\rfloor}$.
An $R$-algebra automorphism acting on $V$ by $P\in\GL(V)$ takes
$\Omega$ to $\det(P)\Omega$.
\end{lemma}
\begin{proof}
The Clifford PBW theorem over a commutative coefficient ring gives
\eqref{eq:PBW-basis}; see \cite[Lemmas~2.10 and~2.15]{HM24}.
In particular $R$ embeds in $C$, and $D=C\otimes_RF$ is a
$2^n$-dimensional $F$-domain, hence a division algebra.
If the form had a nonzero radical vector $v\in V\otimes_\kk F$,
then $v^2=0$ in $D$, contrary to PBW and the domain property.
Thus its matrix is nonsingular; this is also the argument of
\cite[Lemma~3.16]{HM24}.

Diagonalize the form over $F$.  In the resulting orthogonal basis
$u_1,\ldots,u_n$ the distinct generators anticommute and
$u_i^2=a_i\in F^\times$.  The antisymmetrized volume is a nonzero
scalar multiple of $u_1\cdots u_n$; moving generators across it
gives \eqref{eq:volume-identities}.  For the square, the scalar
arising from the basis change is its determinant, so the formula
is exactly the signed Gram determinant in the stated basis.

For completeness, conjugation by $u_i$ multiplies an ordered
monomial $u_J$ by $(-1)^{|J|-\mathbf1_{i\in J}}$.
Thus the monomials commuting with every $u_i$ are just $1$ when
$n$ is even and $1,u_1\cdots u_n$ when $n$ is odd.
The monomials commuting with every $u_i u_j$ are always $1$ and
$u_1\cdots u_n$.  Intersecting their span with the even part
retains the second one exactly when $n$ is even.
This proves the asserted center descriptions over $F$.

To recover the affine centers, antisymmetrize every subset of the
original basis.  Each resulting element has leading ordered PBW
coefficient one, and its other terms have smaller vector length.
These elements form an $R$-basis by a unitriangular change of basis.
Consequently an element of $F+F\Omega$ that belongs to $C$ has
both coefficients in $R$.  This proves \eqref{eq:ordinary-center}
and \eqref{eq:even-center} over $R$, as in
\cite[Theorem~3.18]{HM24}.

The central field of $D$ has degree one over $F$ in even dimension
and degree two in odd dimension.  Since the square of the PI degree
is the dimension over the central field \cite[Chapter~13]{MR01},
the displayed PI degree follows.  Finally, alternating
multilinearity in \eqref{eq:full-volume} gives the determinant
transformation rule.
\end{proof}

For a $\kk$-algebra $A$, we write
\begin{equation}\label{eq:ozone-definition}
 \Oz(A)=\{\phi\in\Aut_\kk(A):\phi(z)=z\text{ for every }z\in Z(A)\}.
\end{equation}
This definition includes ungraded automorphisms.
For a group $G$ acting on $A$, its fixed algebra is
$A^G=\{a\in A:g(a)=a\text{ for every }g\in G\}$.
An inclusion $Z(A)\subseteq Z(A^{\Oz(A)})$ always holds.
When both rings are finite domains over a common central subalgebra,
we call the associated finite morphism
$\Spec Z(A^{\Oz(A)})\longrightarrow\Spec Z(A)$ the
\emph{center cover}.  Its generic degree means the degree of the
corresponding fraction-field extension.

% END Preliminaries.tex

% BEGIN Structure.tex
\section{The Quadratic Centralizer and Ordinary Clifford Ozone Groups}
\label{sec:ordinary-structure}

We first study the simultaneous isometries of the defining symmetric
matrices. The base-point-free condition in Le Bruyn's regularity
criterion \cite{LB95,CV10} imposes a useful restriction on their common
centralizer. In the notation below, an orthogonal decomposition is
required to be orthogonal for every form in the system.

Recovering simultaneous isometries from an adjoint algebra is a standard
method \cite{BW12}.  The correspondence between simultaneous blocks
and orthogonal idempotents of the quadratic center is established in
\cite[Theorem~2.4]{FHH26}, with a linear-algebra algorithm in its
Section~2.3.  In the notation of that paper, the quadratic center is
$\{S:M_aS=S^{\mathsf t}M_a\text{ for all }a\}$, generally a
Jordan algebra.  A nonsingular $M_0$ identifies it with the
self-adjoint part of the centralizer below.  Base-point freeness
forces that part to be the entire centralizer and makes it reduced.
There is also a close antecedent for the group of signs: Gong and
Stolovitch prove that deck transformations associated with a
base-point-free quadratic map form an elementary abelian $2$-group
\cite[Lemma~2.1]{GS16}.  We include the direct argument needed for
the Clifford ozone and fixed-algebra calculations.

\begin{theorem}\label{thm:centralizer}
Let $\Bbbk$ be an algebraically closed field of characteristic zero,
let $V$ be a nonzero finite-dimensional $\Bbbk$-vector space, and let
$b_1,\ldots,b_m$ be symmetric bilinear forms on $V$ such that
\[
 b_a(v,v)=0\text{ for every }a\quad\Longrightarrow\quad v=0.
\]
Assume that $b_0$ is a nonsingular form in their linear span, and define
$T_a\in\operatorname{End}_{\Bbbk}(V)$ by
$b_a(u,v)=b_0(T_a u,v)$. Put
\[
 \mathcal E=\{S\in\operatorname{End}_{\Bbbk}(V):ST_a=T_aS
                   \text{ for }1\leq a\leq m\}.
\]
Then $\mathcal E$ is a reduced commutative algebra, and hence
$\mathcal E\cong\Bbbk^r$ for some $r\geq1$.
If $\rho_1,\ldots,\rho_r$ are its primitive idempotents, the spaces
$V_j=\rho_jV$ give, up to permutation, the unique finest simultaneous
orthogonal decomposition
\begin{equation}\label{eq:canonical-blocks}
 V=V_1\mathbin{\perp}\cdots\mathbin{\perp}V_r.
\end{equation}
The simultaneous isometry group is
\begin{equation}\label{eq:simultaneous-isometries}
 \begin{aligned}
 H&=\{P\in\mathrm{GL}(V):b_a(Pu,Pv)=b_a(u,v)
                 \text{ for every }a,u,v\}\\
  &=\left\{\sum_{j=1}^r\varepsilon_j\rho_j:
                  \varepsilon_j\in\{1,-1\}\right\}
   \cong C_2^r.
 \end{aligned}
\end{equation}
Moreover, $\mathcal E=\operatorname{span}_{\Bbbk}H$.
In particular, $\mathcal E$ and \eqref{eq:canonical-blocks} are
independent of the chosen nonsingular member $b_0$ and of the basis
of the span of the forms.
\end{theorem}

\begin{proof}
Let $*$ denote the adjoint with respect to $b_0$. Each $T_a$ is
self-adjoint, so $\mathcal E$ is stable under $*$. For $S\in\mathcal E$,
\begin{equation}\label{eq:adjoint-all-forms}
 b_a(Su,v)=b_0(T_aSu,v)=b_0(T_au,S^*v)=b_a(u,S^*v).
\end{equation}
We show first that $\mathcal E$ has no nonzero skew-adjoint element.
Suppose $K\in\mathcal E$ and $K^*=-K$.
If $Kv=\lambda v$ for $v\ne0$ and $\lambda\ne0$, then
\[
 \lambda b_a(v,v)=b_a(Kv,v)=-b_a(v,Kv)=-\lambda b_a(v,v).
\]
Thus $b_a(v,v)=0$ for every $a$, contrary to the hypothesis.
Since the field is algebraically closed, the remaining possibility
for a nonzero $K$ is that it is nilpotent. Let $s\geq2$ be its
nilpotency index, set $h=\lceil s/2\rceil<s$, and choose $w$ such
that $K^hw\ne0$. Repeatedly applying
\eqref{eq:adjoint-all-forms} gives
\[
 b_a(K^hw,K^hw)=(-1)^h b_a(w,K^{2h}w)=0
\]
for every $a$, again a contradiction. Therefore $K=0$.

For any $S\in\mathcal E$, the element $S-S^*$ is skew-adjoint;
hence $S=S^*$. Since the adjoint reverses products, for
$S,T\in\mathcal E$ we obtain
\[
 ST=(ST)^*=T^*S^*=TS.
\]
Thus $\mathcal E$ is commutative. A nonzero nilpotent
$N\in\mathcal E$ would be self-adjoint, and the same choice of
$h,w$ would give
\[
 b_a(N^hw,N^hw)=b_a(w,N^{2h}w)=0
\]
for all $a$. Consequently $\mathcal E$ is reduced. A reduced
finite-dimensional commutative algebra over $\Bbbk$ is a product
of copies of $\Bbbk$, giving $\mathcal E\cong\Bbbk^r$.

The idempotents $\rho_j$ are self-adjoint and commute with all $T_a$.
For $i\ne j$, this gives
\[
 b_a(\rho_i u,\rho_jv)=b_0(T_au,\rho_i\rho_jv)=0.
\]
They therefore give \eqref{eq:canonical-blocks}. Conversely, the
projection onto a summand in any simultaneous orthogonal decomposition
is self-adjoint for $b_0$ and commutes with each $T_a$. It is thus an
idempotent of $\mathcal E$, and so is a sum of the $\rho_j$. This proves
the asserted uniqueness and fineness.

If $P$ preserves all $b_a$, it also preserves $b_0$, and
\[
 b_0(P^{-1}T_aPu,v)=b_a(Pu,Pv)=b_a(u,v)=b_0(T_au,v).
\]
Thus $P\in\mathcal E$. Conversely, an invertible $P\in\mathcal E$
preserves every $b_a$ exactly when $P^*P=1$. Since $*=\mathrm{id}$
on $\mathcal E$, these are precisely the solutions of $P^2=1$ in
$\Bbbk^r$, which are the independent signs in
\eqref{eq:simultaneous-isometries}.
For each $j$, let $h_j$ negate $V_j$ and fix the other summands.
Then $h_j\in H$ and $\rho_j=(1-h_j)/2$, proving
$\mathcal E=\operatorname{span}_{\Bbbk}H$. The last assertion follows
because $H$ depends only on the original span of forms.
\end{proof}

We apply this to a regular graded Clifford algebra. In the presentation
\[
 x_ix_j+x_jx_i=2\sum_{a=1}^n(M_a)_{ij}y_a,
 \  y_a\text{ central},
\]
the central coefficient algebra is $R=\Bbbk[y_1,\ldots,y_n]$.
The factor $2$ makes the Gram matrix over $\operatorname{Frac}(R)$
equal to $M(y)=\sum_a y_aM_a$.
By Lemma~\ref{lem:PBW-center}, this matrix is nonsingular over
$\operatorname{Frac}(R)$. Hence its determinant is a nonzero
polynomial, and the infinitude of $\Bbbk$ gives a nonsingular scalar
member $M_0$ of the span of the $M_a$. Thus the construction in
Theorem~\ref{thm:centralizer} is always available.

\begin{theorem}\label{thm:ozone}
Let $\Bbbk$ be an algebraically closed field of characteristic zero,
let $n\geq1$, and let $M_1,\ldots,M_n$ be symmetric
$n\times n$ matrices whose associated quadric system is base-point-free. Let $C$ be the graded $\Bbbk$-algebra on degree-one
generators $x_1,\ldots,x_n$ and central degree-two generators
$y_1,\ldots,y_n$, with relations
\[
 x_ix_j+x_jx_i=2\sum_{a=1}^n(M_a)_{ij}y_a.
\]
Put $R=\Bbbk[y_1,\ldots,y_n]$, $V=C_1$, choose a nonsingular
$M_0\in\operatorname{span}_{\Bbbk}\{M_a\}$, and let
\[
 \mathcal E=\{S\in\operatorname{End}_{\Bbbk}(V):
             S(M_0^{-1}M_a)=(M_0^{-1}M_a)S\text{ for all }a\}.
\]
Let $\rho_1,\ldots,\rho_r$ be the primitive idempotents of $\mathcal E$,
and put $d_j=\dim_{\Bbbk}(\rho_jV)$. Then every $R$-algebra
automorphism of $C$ is graded, and
\begin{equation}\label{eq:coefficient-fixing-group}
 \operatorname{Aut}_{R\text{-alg}}(C)
 =\left\{\phi_{\varepsilon}:\ 
      \phi_{\varepsilon}|_{\rho_jV}=\varepsilon_j\mathrm{id},\ 
      \varepsilon_j\in\{1,-1\}\right\}.
\end{equation}
The full, ungraded ozone group is
\begin{equation}\label{eq:ordinary-ozone-classification}
 \operatorname{Oz}(C)=
 \begin{cases}
  \operatorname{Aut}_{R\text{-alg}}(C)
       \cong C_2^r,& n\text{ even},\\[2mm]
  \left\{\phi_{\varepsilon}:\prod_{j=1}^r
                      \varepsilon_j^{d_j}=1\right\}
       \cong C_2^{r-1},& n\text{ odd}.
 \end{cases}
\end{equation}
The algebra $\mathcal E$ and the unordered block dimensions
$d_1,\ldots,d_r$ are invariants of the graded algebra $C$.
\end{theorem}

\begin{proof}
The base-point-free regularity theorem gives a noetherian AS-regular
domain generated in degree one \cite[Theorem~1.1]{CV10}; its Clifford
PBW structure and center are recalled in Lemma~\ref{lem:PBW-center}.
We first check gradedness directly. If $\phi$ fixes $R$ and
$0\ne v\in C_1$, then $0\ne v^2\in R$ and
\[
 \phi(v)^2=\phi(v^2)=v^2.
\]
If $h$ is the largest degree of $\phi(v)$, the largest degree of its
square is $2h$, since the square of its highest homogeneous component
does not vanish in a domain. Hence $h=1$. Writing
$\phi(v)=a+w$ with $a\in\Bbbk$, $w\in C_1$, the degree-zero
component of the same identity gives $a^2=0$, and so $a=0$.
Applying this also to $\phi^{-1}$ proves $\phi(C_1)=C_1$.
This direct argument is compatible with the general gradedness result
for ozone automorphisms \cite[Lemma~1.9]{CGWZ25}.

In coefficient-column coordinates on $V$, preservation of the defining
relations is exactly
\[
 P^{\mathsf T}M_aP=M_a\ (1\leq a\leq n).
\]
Every such $P$ extends, fixing $R$, to an automorphism of the displayed
presentation, and $P^{-1}$ gives its inverse. Theorem~\ref{thm:centralizer}
therefore proves \eqref{eq:coefficient-fixing-group}.

If $n$ is even, Lemma~\ref{lem:PBW-center} gives $Z(C)=R$, so this
is already the ozone group. If $n$ is odd, that lemma gives
$Z(C)=R\oplus R\omega$, where $\omega$ is the antisymmetrized
Clifford volume. Alternating multilinearity gives
\[
 \phi_P(\omega)=\det(P)\omega.
\]
Thus $\phi_P$ fixes the whole center exactly when $\det(P)=1$.
For the block signs, $\det(P)=\prod_j\varepsilon_j^{d_j}$.
Since the sum of the $d_j$ is odd, at least one $d_j$ is odd;
the determinant character is therefore nontrivial and its kernel has
index two. This proves \eqref{eq:ordinary-ozone-classification}.

Finally, $R$ is intrinsically the algebra generated by the squares
$v^2$, $v\in C_1$. Indeed, polarization gives every anticommutator,
and linear independence of the $M_a$ implies that these span the
degree-two space generated by the $y_a$. Consequently
$\operatorname{Aut}_{R\text{-alg}}(C)$ is intrinsic to the graded
algebra. By Theorem~\ref{thm:centralizer}, its linear span is
$\mathcal E$, so the algebra $\mathcal E$, its primitive idempotents
and their image dimensions are intrinsic as well.
\end{proof}

The computation of $\mathcal E$ uses linear equations rather than
nonlinear isometry equations. After choosing $M_0$, one solves
$ST_a=T_aS$. A general element of $\mathcal E\cong\Bbbk^r$ has
$r$ distinct eigenvalues $\lambda_1,\ldots,\lambda_r$; its primitive
idempotents are obtained by the interpolation formulas
\[
 \rho_i=\prod_{j\ne i}\frac{S-\lambda_j1}{\lambda_i-\lambda_j}.
\]
Their ranks give the dimensions $d_i$ needed in
\eqref{eq:ordinary-ozone-classification}.

\begin{theorem}\label{thm:realization}
Let $\Bbbk$ be an algebraically closed field of characteristic zero,
let $n\geq3$, and let $n=d_1+\cdots+d_r$ be any partition into
positive integers. There exists a base-point-free system of $n$
linearly independent symmetric $n\times n$ matrices whose regular
graded Clifford algebra, with the factor-$2$ presentation of
Theorem~\ref{thm:ozone}, has canonical block dimensions
$d_1,\ldots,d_r$.
Consequently, for even $n\geq4$, the ozone groups of these regular
graded Clifford algebras are exactly
\[
 C_2^s\ (1\leq s\leq n),
\]
and for odd $n\geq3$ they are exactly
\[
 C_2^s\ (0\leq s\leq n-1).
\]
\end{theorem}

\begin{proof}
If every $d_j=1$, take the coordinate-square matrices. Their quadrics
are base-point-free, their common centralizer is the diagonal algebra,
and the resulting Clifford algebra is the negative skew polynomial
ring on $n$ generators.

Otherwise, choose two coordinate indices $a,b$ in one prescribed
block and a third index $c$. Choose a diagonal matrix $D$ with all
entries distinct, assigning the values $1,2,3$ to $a,b,c$, respectively.
Let $J_d$ be the all-ones $d\times d$ matrix. Use the matrices
\begin{equation}\label{eq:realization-matrices}
 I_n,\quad D,\quad
 J_{d_1}\oplus\cdots\oplus J_{d_r},\quad
 E_{kk}\quad(k\notin\{a,b,c\}).
\end{equation}
There are $n$ of them. The $n-1$ diagonal matrices in this list
are independent: restriction to the selected three coordinates reduces
any dependence between $I_n,D$ to three distinct diagonal entries.
The remaining block matrix has a nonzero off-diagonal entry at
$(a,b)$, so the whole list is independent.

To check base-point-freeness, a common zero must have all coordinates
outside $\{a,b,c\}$ equal to zero. Denote its remaining coordinates
by $A,B,C$. The first two quadrics give
\begin{equation}\label{eq:realization-three-coordinates}
 A^2+B^2+C^2=0,\  A^2+2B^2+3C^2=0.
\end{equation}
If all three selected indices belong to one block, the third quadric
is $(A+B+C)^2=0$. Substitution of $C=-A-B$ into
\eqref{eq:realization-three-coordinates} gives
\[
 A^2+AB+B^2=0,\  B(2A+B)=0.
\]
If $B=0$, then $A=0$; otherwise $2A+B=0$ and the first equation
gives $3B^2/4=0$, again impossible unless $B=0$. Thus $A=B=C=0$.
If $c$ lies in a different block, the third quadric is
$(A+B)^2+C^2=0$. Subtracting the first equation in
\eqref{eq:realization-three-coordinates} gives $2AB=0$.
In either case $A=0$ or $B=0$, the two distinct diagonal coefficients
in \eqref{eq:realization-three-coordinates} force all coordinates
to vanish. Hence the system is base-point-free.

Finally, a matrix commuting with $D$ is diagonal. It commutes with
$J_{d_1}\oplus\cdots\oplus J_{d_r}$ exactly when its diagonal
entries are constant on each prescribed block. The additional
coordinate matrices impose no further condition on such a diagonal
matrix. Thus $\mathcal E\cong\Bbbk^r$ with precisely the required
block dimensions. The assertions about the possible ozone groups
now follow from Theorem~\ref{thm:ozone}.
\end{proof}

\begin{corollary}\label{cor:generic-ozone}
Let $\Bbbk$ be an algebraically closed field of characteristic zero
and let $n\geq3$. In the parameter space of base-point-free systems
of $n$ symmetric $n\times n$ matrices, there
is a nonempty Zariski-open subset on which the associated regular
graded Clifford algebra $C$ has
\[
 \operatorname{Oz}(C)\cong
 \begin{cases}
  C_2,&n\text{ even},\\
  \{1\},&n\text{ odd}.
 \end{cases}
\]
For $n=1$, the regular graded Clifford algebra is a polynomial ring
and its ozone group is trivial. For $n=2$, every regular graded
Clifford algebra in the setting of Theorem~\ref{thm:ozone} has
ozone group $C_2^2$.
\end{corollary}

\begin{proof}
On the open set where the first matrix is nonsingular, the equations
defining $\mathcal E$ are linear equations in its entries, with
coefficients regular after inverting that determinant. The condition
$\dim\mathcal E=1$ is therefore open, since scalars always belong
to $\mathcal E$. Theorem~\ref{thm:realization}, applied to the
one-block partition, gives a base-point-free point in this open set.
Theorem~\ref{thm:ozone} gives the displayed groups.

For $n=1$, eliminating the central degree-two generator gives
$C=\Bbbk[x]$. For $n=2$, choose a nonsingular member $M_0$ and
an independent member $M_1$ of the two-dimensional matrix span.
Then $T=M_0^{-1}M_1$ is nonscalar and
$\mathcal E=\operatorname{Cent}(T)$. A nonscalar $2\times2$
matrix has centralizer $\Bbbk[T]$ of dimension two. By
Theorem~\ref{thm:centralizer} this algebra is reduced, so $T$ has
two distinct eigenvalues and $\mathcal E\cong\Bbbk^2$.
The even-dimensional case of Theorem~\ref{thm:ozone} completes
the proof.
\end{proof}

% END Structure.tex

% BEGIN Determinants.tex
\section{Reduced Discriminants}\label{sec:determinants}

The geometry of the original central spectrum belongs to the classical
theory of regular graded Clifford algebras, including Le Bruyn's study
of central singularities \cite{LB95}. This section records auxiliary
discriminant facts in the form used for the affine fixed-center covers.
We include the direct arguments for completeness and make no claim of
independent novelty for reducedness of the determinant divisor or
normality of the original center.
The covers studied later compare that center with the center of its
ozone fixed algebra.

\begin{lemma}\label{lem:reduced-determinant}
Let $\kk$ be an algebraically closed field of characteristic zero, and
let $C=C(M_1,\ldots,M_n)$ be a regular graded Clifford algebra in
\eqref{eq:Clifford-presentation}, with
$R=\kk[y_1,\ldots,y_n]$ and $M(\mathbf y)=\sum_a y_aM_a$.
Then $\det M(\mathbf y)$ is nonzero and squarefree.  At the generic
point of each irreducible component of its zero divisor, the matrix
$M(\mathbf y)$ has corank one.  Consequently, for any constant
simultaneous orthogonal decomposition of $\kk^n$, the block
determinants are squarefree and pairwise coprime.
\end{lemma}

\begin{proof}
The determinant is nonzero by Lemma~\ref{lem:PBW-center}.  The
base-point-free condition persists after any field extension: by the
homogeneous Nullstellensatz, a power of the irrelevant ideal is
contained in the ideal generated by the quadrics
$q_a(v)=v^{\mathsf t}M_av$, and this containment persists after
scalar extension.

Let $h$ be an irreducible factor of the determinant, put
$\mathcal R=R_{(h)}$ and $\kappa=\Frac(R/(h))$, and let $c\geq1$
be the corank of $M(\mathbf y)$ over $\kappa$.  A symmetric matrix
of rank $n-c$ over a field has a nonsingular principal minor of
that size.  After permuting the basis, write over $\mathcal R$
\[
 M(\mathbf y)=\begin{pmatrix}U&T\\T^{\mathsf t}&Q\end{pmatrix},
 \ 
 P=\begin{pmatrix}-U^{-1}T\\I_c\end{pmatrix},\ 
 H=Q-T^{\mathsf t}U^{-1}T,
\]
where $U$ is invertible.  The Schur complement $H$ vanishes modulo
$h$, so $H=hK$ for a symmetric matrix $K$ over $\mathcal R$.
For each parameter $y_a$, direct differentiation gives the exact
identity
\begin{equation}\label{eq:Schur-derivative}
 P^{\mathsf t}M_aP=\frac{\partial H}{\partial y_a}.
\end{equation}
Indeed, both sides equal
\[
 Q_a-T_a^{\mathsf t}U^{-1}T-T^{\mathsf t}U^{-1}T_a
       +T^{\mathsf t}U^{-1}U_aU^{-1}T,
\]
where subscripts denote the corresponding constant blocks of $M_a$.
The derivations preserve $\mathcal R$, because their denominators
remain prime to $h$.  Reduction modulo $h$ therefore gives
\[
 \overline P^{\mathsf t}M_a\overline P
   =\overline{\frac{\partial h}{\partial y_a}}\,\overline K.
\]

If $c\geq2$, the quadratic form defined by $\overline K$ has a
nonzero isotropic vector $z$ over an algebraic closure of $\kappa$.
Then $v=\overline Pz\ne0$ and $q_a(v)=0$ for every $a$, contrary
to base-point-freeness after scalar extension.  Hence $c=1$.
Now $K$ is scalar; if its residue were zero, any nonzero scalar
$z$ would give the same contradiction.  Thus $K$ is a unit of
$\mathcal R$, and
\[
 \det M(\mathbf y)=\det(U)\,hK
\]
has valuation one at $(h)$.  This proves squarefreeness.  In a
simultaneously orthogonal block basis, the determinant is the
product of the block determinants, up to a nonzero scalar.
Their squarefreeness and pairwise coprimality follow.
\end{proof}

Normality of the original center is a known consequence of the general
theory of noetherian graded PI rings of finite global dimension
\cite{SZ94}. We recall this fact, with a direct quadratic-cover proof,
for use in the fixed-center calculation.

\begin{corollary}\label{cor:normal-ordinary-center}
Let $\kk$ be an algebraically closed field of characteristic zero,
and let $C=C(M_1,\ldots,M_n)$ be a regular graded Clifford algebra
in \eqref{eq:Clifford-presentation}.  Then $Z(C)$ is a normal domain.
\end{corollary}

\begin{proof}
For even $n$, the center is the polynomial ring $R$.  For odd $n$,
Lemma~\ref{lem:PBW-center} gives
\[
 Z(C)=R[\Omega]\cong R[z]/(z^2-\delta),\ 
 \delta=(-1)^{n(n-1)/2}\det M(\mathbf y).
\]
This is a domain and a complete intersection, so it satisfies
Serre's condition $(S_2)$ \cite[Tag~00SB]{Stacks}.
Let $\mathfrak p$ be a height-one prime of $R$.
If $\delta\notin\mathfrak p$, the quadratic extension is
\'{e}tale over the discrete valuation ring $R_{\mathfrak p}$,
and its local rings are regular.  If $\delta\in\mathfrak p$,
Lemma~\ref{lem:reduced-determinant} gives
$\delta=u\pi$ for a unit $u$ and a uniformizer $\pi$ of
$R_{\mathfrak p}$.  In the extension the maximal ideal is
generated by $z$, since $\pi=u^{-1}z^2$.  This local ring is
again regular of dimension one.
The extension is finite free over $R$, so height-one primes in
the center lie over height-one primes of $R$.  Thus the center
satisfies $(R_1)$.  Serre's criterion gives normality
\cite[Tag~031S]{Stacks}.
\end{proof}

% END Determinants.tex

% BEGIN Fixed.tex
\section{Fixed Algebras and Their Centers}\label{sec:fixed}

Throughout this section, $A$ is a regular graded Clifford algebra over an
algebraically closed field $\kk$ of characteristic zero, $V=A_1$ has
dimension $n$, and $R=\kk[y_1,\ldots,y_n]$ is its central polynomial
subalgebra.  We retain the normalization
\[
 uv+vu=2b(u,v),\ 
 b(u,v)=u^{\mathsf t}M(\mathbf y)v
 \quad(u,v\in V),
\]
where the last formula uses the coordinate vectors of $u$ and $v$, and
$M(\mathbf y)=\sum_\ell y_\ell M_\ell$.
The classical Clifford-algebra facts used below are the description of
the center, the simplicity of an even Clifford algebra in odd dimension,
and the quadratic center of an even Clifford algebra in even dimension;
see \cite[Proposition~11.6 and Example~13.5]{EKM08} and the graded
Clifford-algebra formulation in \cite[Theorem~3.18]{HM24}.  The point of this section
is to retain the integral structure over $R$, including the fibers on
the discriminant.

Let
\[
 \begin{gathered}
 V=V_1\oplus\cdots\oplus V_r,\  d_i=\dim_\kk V_i,\\
 I_0=\{i:d_i\text{ is even}\},\quad
 I_1=\{i:d_i\text{ is odd}\},\quad e=|I_0|.
 \end{gathered}
\]
Here the summands are the intrinsic orthogonal blocks of
Theorem~\ref{thm:centralizer}.  Choose an ordered basis
$v_{i1},\ldots,v_{id_i}$ of each block, and order the full basis block
by block.  Put
\begin{equation}\label{eq:block-volumes}
 \omega_i=\frac{1}{d_i!}\sum_{\sigma\in S_{d_i}}
 \operatorname{sgn}(\sigma)
 v_{i,\sigma(1)}\cdots v_{i,\sigma(d_i)},\ 
 \delta_i=(-1)^{d_i(d_i-1)/2}\det(M(\mathbf y)|_{V_i}).
\end{equation}
Then $\omega_i^2=\delta_i$.
Let $\mathcal C_i$ be the Clifford $R$-subalgebra generated by $V_i$, with
Clifford parity decomposition $\mathcal C_i=\mathcal C_i^0\oplus\mathcal C_i^1$.  Clifford parity
counts the number of vectors modulo two; elements of $R$ have parity
zero.  Orthogonality gives the graded tensor product decomposition
\[
 A=\mathcal C_1\mathbin{\widehat\otimes}_R\cdots
       \mathbin{\widehat\otimes}_R\mathcal C_r.
\]
In particular,
\begin{equation}\label{eq:fixed-B}
 B=\mathcal C_1^0\otimes_R\cdots\otimes_R\mathcal C_r^0
\end{equation}
is an ordinary tensor product of commuting subalgebras.  Write
$F=\Frac(R)$ and $D=A\otimes_R F$.

\begin{proposition}\label{prop:fixed-parity}
Let $A$ be a regular graded Clifford algebra over an algebraically
closed field $\kk$ of characteristic zero, with degree-one space
of dimension $n$.  Let $R=\kk[y_1,\ldots,y_n]$ be its central
polynomial subalgebra, and let $V=\bigoplus_{i=1}^r V_i$ be its
intrinsic orthogonal block decomposition.  Define $d_i,I_0,I_1$ and $B$
as above, and put $G=\Oz(A)$.
If $n$ is even, then
\begin{equation}\label{eq:fixed-even}
 A^G=B,\  \rank_R A^G=2^{n-r}.
\end{equation}
If $n$ is odd, then
\begin{equation}\label{eq:fixed-odd}
 A^G=B\oplus
 \left(\mathbin{\widehat\otimes}_{i=1}^r E_i\right),
 \ 
 E_i=\begin{cases}\mathcal C_i^0&i\in I_0,\\ \mathcal C_i^1&i\in I_1,\end{cases}
 \  \rank_R A^G=2^{n-r+1}.
\end{equation}
These are equalities of $R$-submodules of $A$, with multiplication
inherited from $A$.  In either case $A^G$ is generated over $R$ by the
products of two basis vectors from the same block; when $n$ is odd,
one must also include the products containing one basis vector from
each odd-dimensional block, in block order.
\end{proposition}

\begin{proof}
The PBW basis is indexed by subsets of the chosen basis of $V$.
A basis monomial has a block-parity vector
$p=(p_1,\ldots,p_r)\in\mathbb F_2^r$, where $p_i$ is the number of
its vectors from $V_i$ modulo two.  A block-sign automorphism
$\varepsilon=(\varepsilon_1,\ldots,\varepsilon_r)$ multiplies this
monomial by $\prod_i\varepsilon_i^{p_i}$.

For even $n$, Theorem~\ref{thm:ozone} identifies $G$ with all block
signs, so only $p=0$ survives.  For odd $n$, the same theorem identifies
$G$ with the kernel of the nontrivial character with exponent vector
$(d_1,\ldots,d_r)$ modulo two.  Its annihilator consists of $0$ and
this exponent vector.  The corresponding PBW spans are exactly the
two summands in \eqref{eq:fixed-odd}.  Each prescribed block-parity
vector occurs in $2^{n-r}$ basis monomials, proving the ranks.

Every even monomial in a block is a product of pairs.  Every odd
monomial in a block is an even monomial followed by a basis vector.
Moving the even factors through the other blocks introduces no signs.
This proves the assertion about generators.
\end{proof}

We will use the following integral observation in the center calculation.
For every subset $J$ of the full ordered basis, let $c_J$ be the
antisymmetrized product of the vectors in $J$, and put $c_\varnothing=1$.
The leading ordered PBW monomial of $c_J$ has coefficient one; all
other terms have smaller vector length.  The transition matrix from
$\{c_J\}$ to the ordered PBW basis is therefore unitriangular over $R$.
In particular, $\{c_J\}$ is an $R$-basis of $A$.  Because distinct
blocks are orthogonal, a product of block volumes is precisely the
corresponding $c_J$, with the chosen block ordering.  Consequently,
an $F$-linear combination of distinct block-volume products belongs
to $A$ if and only if every coefficient belongs to $R$.  This gives
an integral intersection argument without clearing denominators.

\begin{theorem}\label{thm:fixed-center}
Let $A$ be a regular graded Clifford algebra on an $n$-dimensional
degree-one space over an algebraically closed field $\kk$ of
characteristic zero, with central polynomial subalgebra
$R=\kk[y_1,\ldots,y_n]$ and intrinsic orthogonal blocks
$V=\bigoplus_{i=1}^r V_i$.  Put $d_i=\dim_\kk V_i$,
$I_0=\{i:d_i\text{ is even}\}$, $I_1=\{i:d_i\text{ is odd}\}$,
$e=|I_0|$, and $G=\Oz(A)$.  Let $\omega_i$ and $\delta_i$ be the
block volumes and signed determinants in \eqref{eq:block-volumes}.
If $n$ is even, then
\begin{equation}\label{eq:fixed-center-even}
 Z(A^G)=R[\omega_i:i\in I_0]
 \cong R[t_i:i\in I_0]/(t_i^2-\delta_i:i\in I_0).
\end{equation}
This center is free of rank $2^e$ over $R$.

If $n$ is odd, put $o=|I_1|$ and
\begin{equation}\label{eq:odd-volume}
 W=\prod_{i\in I_1}\omega_i,\ 
 \delta_{\mathrm{odd}}=(-1)^{o(o-1)/2}\prod_{i\in I_1}\delta_i.
\end{equation}
The products follow the fixed block order.  Then
\begin{equation}\label{eq:fixed-center-odd}
 Z(A^G)=R[\omega_i:i\in I_0,W]
 \cong
 \frac{R[t_i:i\in I_0,w]}
 {(t_i^2-\delta_i:i\in I_0,\ w^2-\delta_{\mathrm{odd}})}.
\end{equation}
This center is free of rank $2^{e+1}$ over $R$.  Under this
identification the inclusion of the original center is
\begin{equation}\label{eq:odd-center-inclusion}
 Z(A)=R[\Omega]\ \longrightarrow\ Z(A^G),\ 
 \Omega=\left(\prod_{i\in I_0}\omega_i\right)W.
\end{equation}
In particular, both displayed presentations are complete intersections
over $R$.
\end{theorem}

\begin{proof}
Regularity gives the PBW property and the domain property for $A$.
Thus $D=A\otimes_R F$ is a finite-dimensional domain over $F$, and
is a division algebra.  Lemma~\ref{lem:PBW-center} gives
$\det M(\mathbf y)\ne0$, so orthogonality shows that every block
form is nondegenerate over $F$.
Set $B_F=B\otimes_R F$.  The classical Clifford center theorem
\cite[Proposition~11.6]{EKM08} gives
\[
 Z(\mathcal C_i^0\otimes_R F)=
 \begin{cases}F[\omega_i]&i\in I_0,\\F&i\in I_1.\end{cases}
\]
For $d_i=1$, the second equality is simply $\mathcal C_i^0=R$.
After extending scalars to an algebraic closure of $F$, an
even-dimensional block contributes two simple matrix factors, while
an odd-dimensional block contributes one.  Their tensor product
therefore has center of dimension $2^e$.  The $2^e$ squarefree
products of the even block volumes are linearly independent by PBW
and central in $B_F$, so
\begin{equation}\label{eq:center-B-field}
 Z(B_F)=F[\omega_i:i\in I_0].
\end{equation}
This is a field because $B_F$ is a subalgebra of the division algebra
$D$.  The signed-determinant formula for each volume is the usual
Clifford volume calculation, equivalently the signed discriminant
formula in \cite[Example~13.5]{EKM08}.

If $n$ is even, Proposition~\ref{prop:fixed-parity} gives $D^G=B_F$.
Intersecting \eqref{eq:center-B-field} with $A$ and using the
antisymmetrized PBW basis gives exactly the first $R$-span in
\eqref{eq:fixed-center-even}.

Suppose now that $n$ is odd.  Then $o$ is odd.  An odd block volume
is central in its own Clifford algebra, and commutes with the even
part of every other block.  Hence $W$ centralizes $B_F$.  Every
$\omega_i$ is invertible over $F$, and multiplication by $\omega_i$
identifies the even and odd parts of an odd-dimensional block over
$F$.  Proposition~\ref{prop:fixed-parity} consequently gives
\begin{equation}\label{eq:odd-fixed-generic}
 D^G=B_F\oplus B_FW.
\end{equation}
Its center is $Z(B_F)\oplus Z(B_F)W$: commutation with $B_F$
forces each of the two coefficients into $Z(B_F)$, and such
coefficients also commute with $W$.  The odd block volumes
anticommute in distinct blocks, so $W^2=\delta_{\mathrm{odd}}$.
The antisymmetrized PBW basis again shows that the integral
intersection has precisely the $R$-basis consisting of the squarefree
even-volume products and those same products multiplied by $W$.
This proves \eqref{eq:fixed-center-odd}.  The expression for $\Omega$
is the full-volume description of the original center in
Lemma~\ref{lem:PBW-center}.

Finally, a quotient by the displayed monic quadratic equations is
free over $R$ on the corresponding squarefree monomials.  Their
images in $A$ are distinct antisymmetrized PBW basis elements.
Thus the presentations have no further relations.  Successively
adjoining these monic equations also shows that they form a regular
sequence, proving the complete-intersection assertion.
\end{proof}

\begin{proposition}\label{prop:normal-fixed-centers}
Let $A$ be a regular graded Clifford algebra over an algebraically
closed field $\kk$ of characteristic zero.  Suppose that its
degree-one space has dimension $n$.  Let $R=\kk[y_1,\ldots,y_n]$
be its central polynomial subalgebra, and let
$V=\bigoplus_{i=1}^r V_i$ be its intrinsic orthogonal block
decomposition.  Then $Z(A^{\Oz(A)})$ is a normal domain.
\end{proposition}

\begin{proof}
Theorem~\ref{thm:fixed-center} presents this center as a domain
\[
 S=R[u_1,\ldots,u_m]/(u_j^2-f_j:1\leq j\leq m),
\]
where the $f_j$ are the even block signed determinants and, in
odd total dimension, the product of the odd block signed
determinants with its specified sign.
Lemma~\ref{lem:reduced-determinant} shows that the $f_j$ are
squarefree and pairwise coprime.  Since $S$ is a complete
intersection, it satisfies $(S_2)$ \cite[Tag~00SB]{Stacks}.

The finite free extension $R\subseteq S$ takes every height-one
prime of $S$ to a height-one prime of $R$.  At such a base prime,
at most one $f_j$ has positive valuation, and that valuation is
one.  Adjoining the square roots of the unit radicands gives an
\'{e}tale extension of a discrete valuation ring.  After localizing
at a prime in this extension, either no further radicand remains,
or the final relation is $u_j^2=\pi a$ with $a$ a unit.
In the latter case the maximal ideal is generated by $u_j$.
Thus every height-one local ring of $S$ is regular.
Serre's criterion now gives normality \cite[Tag~031S]{Stacks}.
\end{proof}

The generic equality \eqref{eq:odd-fixed-generic} should be distinguished
from the affine formula \eqref{eq:fixed-odd}.  In general the odd part
of a block Clifford algebra is not generated over its even part by
the volume before the determinant is inverted.  Accordingly, the
center in \eqref{eq:fixed-center-odd} is exact over $R$, but one
cannot replace \eqref{eq:fixed-odd} by $B\oplus BW$ over $R$.

The next calculation makes the central-rank divisibility in
\cite[Theorem~E]{CGWZ25} explicit for these algebras.  We use the
usual characterization of the PI degree as the square root of the
dimension of the central division algebra; see \cite[Chapter~13]{MR01}.

\begin{theorem}\label{thm:fixed-degree}
Let $A$ be a regular graded Clifford algebra on an $n$-dimensional
degree-one space over an algebraically closed field $\kk$ of
characteristic zero, with central polynomial subalgebra
$R=\kk[y_1,\ldots,y_n]$ and intrinsic orthogonal blocks
$V=\bigoplus_{i=1}^r V_i$.  Put $d_i=\dim_\kk V_i$,
$e=|\{i:d_i\text{ is even}\}|$, and $G=\Oz(A)$.
For $K=\Frac Z(A)$ and $K_G=\Frac Z(A^G)$, one has
\begin{equation}\label{eq:fixed-degree}
 [K_G:K]=2^e,\ 
 \PIdeg(A^G)=2^{(n-r-e)/2}.
\end{equation}
In particular,
\begin{equation}\label{eq:fixed-degree-identity}
 |G|\,[K_G:K]\,\PIdeg(A^G)^2=\PIdeg(A)^2.
\end{equation}
The fixed algebra is commutative precisely when every even-dimensional
block has dimension two and every odd-dimensional block has dimension
one.
\end{theorem}

\begin{proof}
Put $F=\Frac(R)$ and $D=A\otimes_R F$.  Since $R\subseteq A^G$
and $G$ fixes $R$, taking invariants commutes with this localization:
$(A^G)\otimes_R F=D^G$.  This is a finite-dimensional division
algebra, hence is the quotient division algebra of $A^G$.

For even $n$, Proposition~\ref{prop:fixed-parity} and
Theorem~\ref{thm:fixed-center} give
\[
 \dim_F D^G=2^{n-r},\  [K_G:F]=2^e,\  K=F.
\]
For odd $n$, they give
\[
 \dim_F D^G=2^{n-r+1},\  [K_G:F]=2^{e+1},\  [K:F]=2.
\]
In both cases $[K_G:K]=2^e$ and
$\dim_{K_G}D^G=2^{n-r-e}$, proving \eqref{eq:fixed-degree}.
The exponent is an integer: an odd block contributes $d_i-1$ to
$n-r-e$, and an even block contributes $d_i-2$.
The order formula in Theorem~\ref{thm:ozone}, together with
$\PIdeg(A)=2^{\lfloor n/2\rfloor}$, yields
\eqref{eq:fixed-degree-identity}.

Finally, a domain is commutative if and only if its quotient division
algebra has PI degree one.  All the contributions $d_i-1$ and
$d_i-2$ above are nonnegative.  Their sum is zero precisely under
the stated dimension condition.
\end{proof}

\section{The Resulting Center Covers}\label{sec:cover}

The center formulas give finite covers with different behavior in even
and odd dimension.  In even dimension the cover is free over the
original polynomial center and its discriminant is explicit.  In odd
dimension it is a finite group quotient that can fail to be flat.
The local arguments are standard for multiquadratic covers; here
the explicit Clifford centers identify their radicands and fibers.
Finite ozone center covers, including nonmonogenic examples, were
computed for double Ore extensions in \cite{RubianoDO26}.

\begin{proposition}\label{prop:even-cover}
Let $A$ be a regular graded Clifford algebra on an even-dimensional
degree-one space over an algebraically closed field $\kk$ of
characteristic zero.  Let $R=Z(A)=\kk[y_1,\ldots,y_n]$, let
$V=\bigoplus_{i=1}^r V_i$ be its intrinsic orthogonal blocks, and
put $I_0=\{i:\dim V_i\text{ is even}\}$ and $e=|I_0|$.
For the signed determinants $\delta_i$ in
\eqref{eq:block-volumes}, set $S=Z(A^{\Oz(A)})$.
The map $\Spec S\longrightarrow\Spec R$ is finite free of degree
$2^e$, and its non-\'{e}tale locus on the base is exactly
\[
 V\left(\prod_{i\in I_0}\delta_i\right).
\]
If $e\geq1$, its trace discriminant in the squarefree volume basis is
\begin{equation}\label{eq:even-cover-discriminant}
 \operatorname{disc}(S/R)
   =2^{e2^e}\prod_{i\in I_0}\delta_i^{2^{e-1}}.
\end{equation}
For $e=0$, the cover is the identity and its discriminant is one.
\end{proposition}

\begin{proof}
Theorem~\ref{thm:fixed-center} gives a squarefree volume basis over
$R$.  In its presentation the Jacobian matrix of the defining
equations with respect to the variables $t_i$ is diagonal with
entries $2t_i$.  Thus the cover is \'{e}tale wherever all $\delta_i$
are invertible; this is the usual monic-polynomial \'{e}taleness
criterion \cite[Tag~00UC]{Stacks}.  Conversely, if $\delta_i$ vanishes at a
base point, the geometric fiber contains the factor
$\overline\kappa[t_i]/(t_i^2)$ and is not reduced.  A finite
\'{e}tale fiber is reduced, so the cover is not \'{e}tale there.

For a subset $J\subseteq I_0$, write $t_J=\prod_{i\in J}t_i$.
Multiplication by $t_Jt_{J'}$ has no diagonal entries in the
squarefree basis unless $J=J'$.  Hence the trace-pairing matrix is
diagonal, with entries
\[
 \operatorname{Tr}_{S/R}(t_J^2)=2^e\prod_{i\in J}\delta_i.
\]
Every $\delta_i$ occurs in $2^{e-1}$ of these entries.  Taking the
determinant gives \eqref{eq:even-cover-discriminant}.
\end{proof}

\begin{theorem}\label{thm:odd-cover}
Let $A$ be a regular graded Clifford algebra over an algebraically
closed field $\kk$ of characteristic zero.  Suppose that its
degree-one space has odd dimension $n$.  Let $R=\kk[y_1,\ldots,y_n]$
be its central polynomial subalgebra, and let
$V=\bigoplus_{i=1}^r V_i$ be its intrinsic orthogonal block
decomposition.  Put
$I_0=\{i:\dim V_i\text{ is even}\}$, $e=|I_0|$,
$Z=Z(A)$ and $S=Z(A^{\Oz(A)})$.  Use the generators
$t_i,w$ and the element $\Omega=(\prod_{i\in I_0}t_i)w$ in
Theorem~\ref{thm:fixed-center}.  The group
\[
 \Gamma=\left\{(\eta_i,\eta_w)\in\{\pm1\}^{e+1}:
               \left(\prod_{i\in I_0}\eta_i\right)\eta_w=1\right\}
 \cong C_2^e
\]
acts on $S$ by the corresponding signs of $t_i,w$, and $S^\Gamma=Z$.
The center cover $\Spec S\longrightarrow\Spec Z$ is finite of
generic degree $2^e$.  Put $m=e+1$ and relabel its center generators
and radicands as
\[
 (u_1,\ldots,u_m)=(t_i:i\in I_0,w),\ 
 (f_1,\ldots,f_m)=(\delta_i:i\in I_0,\delta_{\mathrm{odd}}),
\]
using any fixed ordering of $I_0$.
For a geometric point of $\Spec Z$, let $\nu$ be the number of
vanishing radicands $f_j$ there.  If $\nu=0$, its geometric fiber
consists of $2^e$ reduced points.  If $\nu\geq1$, its fiber algebra is
\begin{equation}\label{eq:odd-general-fiber}
 \prod_{1\leq a\leq2^{m-\nu}}
 \frac{\overline\kappa[z_1,\ldots,z_\nu]}
 {(z_1^2,\ldots,z_\nu^2,\ z_1\cdots z_\nu)},
\end{equation}
where $\overline\kappa$ is the algebraically closed residue field.
Each geometric point in that fiber has stabilizer of order
$2^{\nu-1}$ in $\Gamma$.

The flat and \'{e}tale loci in $\Spec S$ coincide with the inverse
image of the open subset of $\Spec Z$ where at most one $f_j$
vanishes.  The cover is \'{e}tale
outside a closed subset of codimension at least two in both the
source and the target; in particular, it is a quasi-\'{e}tale cover
of normal affine varieties.  If $e\geq1$, the cover is not flat at the
homogeneous origin, and $S$ cannot be generated by one element as
a $Z$-algebra.
\end{theorem}

\begin{proof}
The defining relations of $S$ are invariant under all signs, and
$\Gamma$ fixes $\Omega$.  Its annihilator on the squarefree
monomial basis consists of the zero exponent vector and the vector
with all entries one.  Therefore
\[
 S^\Gamma=R\oplus R\left(\prod_{i\in I_0}t_i\right)w
          =R\oplus R\Omega=Z.
\]
The algebra $S$ is finite over $R$, hence finite over $Z$; its
generic degree is Theorem~\ref{thm:fixed-degree}.

At a geometric base point, the fiber is obtained from
$u_j^2=f_j$ and $\prod_j u_j=\Omega$.  If every $f_j$ is
nonzero, the square roots have two choices each and the product
condition retains precisely half the choices.  The fiber has
$2^{m-1}=2^e$ reduced points.  Suppose $\nu\geq1$.  The
$m-\nu$ nonzero square roots give $2^{m-\nu}$ choices and are
units.  The remaining product relation is therefore
$z_1\cdots z_\nu=0$, which gives
\eqref{eq:odd-general-fiber}.  Its local factor has dimension
$2^\nu-1$, with basis all squarefree monomials except the product
of all $\nu$ variables.  A stabilizing sign must fix every nonzero
coordinate, and its signs on the $\nu$ zero coordinates must have
product one.  This gives the stabilizer order $2^{\nu-1}$.

If at most $u_j$ can vanish, invert all $f_\ell$ with $\ell\ne j$.
The product relation eliminates
$u_j=\Omega/(\prod_{\ell\ne j}u_\ell)$, giving
\[
 S\left[\left(\prod_{\ell\ne j}f_\ell\right)^{-1}\right]
 \cong
 \frac{Z\left[\left(\prod_{\ell\ne j}f_\ell\right)^{-1}\right]
       [u_\ell:\ell\ne j]}
 {(u_\ell^2-f_\ell:\ell\ne j)}.
\]
Every adjoined square root is a unit, so this is a succession of
standard \'{e}tale extensions \cite[Tag~00UC]{Stacks}.
For $\nu\geq2$, the fiber in \eqref{eq:odd-general-fiber} is not
reduced and its total dimension is
\[
 2^{m-\nu}(2^\nu-1)>2^{m-1}.
\]
It therefore cannot be the fiber of a finite flat module of
generic rank $2^{m-1}$ \cite[Tag~02KB]{Stacks}.
The group $\Gamma$ acts transitively on the geometric points
of this fiber, so flatness at any one of them would imply
flatness at all of them.  For a finite morphism, flatness at all
points over a base point is flatness of the corresponding finite
module over the base local ring, whose fiber would have the
generic dimension.  Hence no point above it is flat, and
the flat and \'{e}tale loci coincide as asserted.

By Lemma~\ref{lem:reduced-determinant}, the $f_j$ are squarefree
and pairwise coprime.  Thus each locus $V(f_j,f_\ell)$ for
$j\ne\ell$ has codimension at least two in $\Spec R$.
Both $S$ and $Z$ are finite free over $R$, so their inverse
images have codimension at least two.  The cover is consequently
\'{e}tale in codimension one; both its source and target are
normal by Corollary~\ref{cor:normal-ordinary-center} and
Proposition~\ref{prop:normal-fixed-centers}.

At the homogeneous origin every radicand vanishes, since it is
homogeneous of positive degree in the $y_a$.  Thus $\nu=m$ and
the fiber has dimension $2^{e+1}-1$.
For $e\geq1$ it is nonflat by the preceding calculation.

Suppose that $S=Z[c]$.  The orbit polynomial
\[
 \prod_{\gamma\in\Gamma}(T-\gamma(c))
\]
is monic of degree $2^e$ with coefficients in $S^\Gamma=Z$.
Consequently $1,c,\ldots,c^{2^e-1}$ generate $S$ as a $Z$-module,
and every fiber has dimension at most $2^e$.  This contradicts
the fiber dimension $2^{e+1}-1$ at the origin when $e\geq1$.
Thus $S$ is not monogenic over $Z$.
\end{proof}

% END Fixed.tex

% BEGIN Specialization.tex
\section{Specialization of the Canonical Blocks}
\label{sec:specialization}

The dimension of a common centralizer can increase under
specialization. For base-point-free Clifford systems, the integral
centralizer retains more information: the special blocks refine the
generic blocks, and every generic ozone automorphism specializes
injectively. The idempotent-lifting step in the proof is the standard
henselian lifting theorem \cite[Tag~09XI]{Stacks}.

\begin{theorem}\label{thm:specialization}
Let $\Bbbk$ be an algebraically closed field of characteristic zero,
let $\mathcal O=\Bbbk[[s]]$, let $K=\Bbbk((s))$, and fix an algebraic closure
$\overline K$ of $K$. Let $n\geq1$, and let
$M_1(s),\ldots,M_n(s)\in M_n(\mathcal O)$ be symmetric matrices whose
special fiber at $s=0$ is base-point-free. Their geometric generic
fiber is then base-point-free as well, as proved below. Let $C_0$ over $\Bbbk$ and $C_{\overline\eta}$ over
$\overline K$ be the corresponding graded Clifford algebras, with
relations
\[
 x_ix_j+x_jx_i=2\sum_{a=1}^n(M_a(s))_{ij}y_a,
 \  y_a\text{ central},
\]
specialized to the respective fields. Write
$d_{\eta,1},\ldots,d_{\eta,r_\eta}$ and
$d_{0,1},\ldots,d_{0,r_0}$ for their canonical block dimensions from
Theorem~\ref{thm:centralizer}. Then there is a partition
\[
 \{1,\ldots,r_0\}=J_1\sqcup\cdots\sqcup J_{r_\eta},
 \  J_i\ne\varnothing,
\]
such that
\begin{equation}\label{eq:partition-specialization}
 d_{\eta,i}=\sum_{j\in J_i}d_{0,j}
 \ (1\leq i\leq r_\eta).
\end{equation}
Every automorphism in $\operatorname{Oz}(C_{\overline\eta})$ is
defined over $K$ and extends uniquely to the displayed presentation
over $\mathcal O$, fixing the $y_a$. Reduction gives an injective homomorphism
\begin{equation}\label{eq:ozone-specialization}
 \operatorname{Oz}(C_{\overline\eta})
   \lhook\joinrel\longrightarrow \operatorname{Oz}(C_0).
\end{equation}
Under the block-sign descriptions, it repeats the sign of generic
block $i$ on each special block indexed by $J_i$.
\end{theorem}

\begin{proof}
The common projective zero locus of the quadrics is a closed subscheme
$X\subseteq\mathbf P^{n-1}_{\mathcal O}$. Its structural morphism is
projective, hence proper \cite[Tag~01WC]{Stacks}, and has closed image
in $\Spec(\mathcal O)$. A nonempty generic fiber would force that image
to contain the closed point, contrary to special base-point-freeness.
Thus the generic fiber is empty, and remains empty after extending
to $\overline K$. Both fibers are therefore base-point-free, and the
height argument following \eqref{eq:BPfree} gives their linear
independence. In particular both Clifford algebras are regular.

Choose $\lambda_a\in\Bbbk$ such that
$M_0(0)=\sum_a\lambda_aM_a(0)$ is nonsingular. Define
\[
 M_0(s)=\sum_a\lambda_aM_a(s),\qquad
 T_a=M_0(s)^{-1}M_a(s).
\]
The determinant of $M_0(s)$ is a unit of $\mathcal O$, so every $T_a$
belongs to $M_n(\mathcal O)$. Put
\[
 \mathcal E_{\mathcal O}=
 \{S\in M_n(\mathcal O):ST_a=T_aS\text{ for all }a\}.
\]
This is a finite free $\mathcal O$-module, since $\mathcal O$ is a discrete valuation
ring and $\mathcal E_{\mathcal O}$ is a submodule of the free module $M_n(\mathcal O)$.
Clearing denominators in the commutation equations identifies
$\mathcal E_{\mathcal O}\otimes_{\mathcal O} K$ with the generic centralizer
$\mathcal E_K$, and field extension identifies
$\mathcal E_K\otimes_K\overline K$ with the geometric generic
centralizer. By Theorem~\ref{thm:centralizer}, $\mathcal E_K$ is
commutative of dimension $r_\eta$. Thus $\mathcal E_{\mathcal O}$ is
commutative and free of rank $r_\eta$.

The submodule $\mathcal E_{\mathcal O}\subseteq M_n(\mathcal O)$ is saturated: if
$sU\in\mathcal E_{\mathcal O}$ for $U\in M_n(\mathcal O)$, then
$s[U,T_a]=0$ implies $[U,T_a]=0$. Consequently reduction induces
an injection of algebras
\begin{equation}\label{eq:integral-centralizer-injection}
 \mathcal E_{\mathcal O}/s\mathcal E_{\mathcal O}\lhook\joinrel\longrightarrow
 \mathcal E_0,
\end{equation}
where $\mathcal E_0$ is the centralizer of the special system.
Theorem~\ref{thm:centralizer} gives
$\mathcal E_0\cong\Bbbk^{r_0}$. The source in
\eqref{eq:integral-centralizer-injection} is therefore reduced;
it has dimension $r_\eta$, and hence is isomorphic to
$\Bbbk^{r_\eta}$.

Completeness makes $\mathcal O$ henselian. By
\cite[Tag~09XI, Lemma~15.11.6(3)]{Stacks}, the primitive idempotents of
$\mathcal E_{\mathcal O}/s\mathcal E_{\mathcal O}$ lift uniquely to idempotents
$\rho_1,\ldots,\rho_{r_\eta}$ of $\mathcal E_{\mathcal O}$. Uniqueness of lifting
shows that they are mutually orthogonal and sum to $1$.
Each $\rho_i\mathcal E_{\mathcal O}$ is a free $\mathcal O$-module whose reduction has
dimension one, so Nakayama's lemma gives
$\rho_i\mathcal E_{\mathcal O}=\mathcal O\rho_i\cong \mathcal O$. It follows that
\begin{equation}\label{eq:split-integral-centralizer}
 \mathcal E_{\mathcal O}=\bigoplus_{i=1}^{r_\eta}\mathcal O\rho_i
               \cong \mathcal O^{r_\eta}.
\end{equation}
In particular, all geometric generic primitive idempotents are
already defined over $K$ and have entries in $\mathcal O$.

Let $\bar\rho_1,\ldots,\bar\rho_{r_0}$ be the primitive idempotents of
$\mathcal E_0$. Their uniqueness gives nonempty disjoint subsets
$J_i$ with
\[
 \rho_i(0)=\sum_{j\in J_i}\bar\rho_j,
 \  \bigsqcup_iJ_i=\{1,\ldots,r_0\}.
\]
The direct summand $\rho_i\mathcal O^n$ of $\mathcal O^n$ is free and has the same
rank on its generic and special fibers. Taking these ranks gives
\eqref{eq:partition-specialization}.

By Theorem~\ref{thm:ozone}, every generic common isometry is a
block sign $P=\sum_i\varepsilon_i \rho_i$, with
$\varepsilon_i\in\{1,-1\}$. It has entries in $\mathcal O$, its inverse
is itself, and its form-preservation identities hold over $\mathcal O$
because they hold over $K$. It therefore extends uniquely to the
Clifford presentation over $\mathcal O$: the defining identities give the
extension, and the Clifford PBW basis over $\mathcal O[y_1,\ldots,y_n]$
gives $\mathcal O$-torsion-freeness and hence uniqueness. Distinct signs have distinct
reductions, since the $\rho_i(0)$ are nonzero orthogonal idempotents.
Finally,
\[
 \det P=\prod_i\varepsilon_i^{d_{\eta,i}}
       =\prod_i\prod_{j\in J_i}\varepsilon_i^{d_{0,j}}.
\]
Reduction therefore also preserves the determinant-one condition
in odd dimension. Theorem~\ref{thm:ozone} now gives
\eqref{eq:ozone-specialization} and its stated block-sign formula.
\end{proof}

The refinement condition is also sufficient. The following construction
realizes every prescribed refinement within the base-point-free locus.

\begin{corollary}\label{cor:refinement-realization}
Let $\Bbbk$ be an algebraically closed field of characteristic zero,
let $n\geq3$, and let $\mathcal P_{\mathrm f}$ and
$\mathcal P_{\mathrm c}$ be partitions of $\{1,\ldots,n\}$ such
that every block of $\mathcal P_{\mathrm f}$ is contained in a
block of $\mathcal P_{\mathrm c}$. There exist $n$ symmetric
matrices in $M_n(\Bbbk[s])$, each of degree at most one in $s$,
whose special fiber at $s=0$ and geometric generic fiber over
$\overline{\Bbbk((s))}$ are base-point-free. For their graded Clifford algebras with the
factor-$2$ presentation of Theorem~\ref{thm:specialization}, the
canonical coordinate blocks are respectively
$\mathcal P_{\mathrm f}$ and $\mathcal P_{\mathrm c}$.
\end{corollary}

\begin{proof}
For a partition $\mathcal P$ of the coordinate indices, define
$J_{\mathcal P}$ by
\[
 (J_{\mathcal P})_{ij}=
 \begin{cases}
 1,&i,j\text{ belong to the same block of }\mathcal P,\\
 0,&\text{otherwise}.
 \end{cases}
\]
Suppose first that $\mathcal P_{\mathrm f}$ has a block containing
distinct indices $a,b$. Choose a third index $c$, and choose a
diagonal matrix $D$ with distinct entries and with entries $1,2,3$
at $a,b,c$. Take
\begin{equation}\label{eq:refinement-pencil}
 I_n,\quad D,\quad
 (1-s)J_{\mathcal P_{\mathrm f}}+sJ_{\mathcal P_{\mathrm c}},
 \quad E_{kk}\ (k\notin\{a,b,c\}).
\end{equation}
At $s=0$ this is precisely the independent, base-point-free system
\eqref{eq:realization-matrices} used for
$\mathcal P_{\mathrm f}$ in Theorem~\ref{thm:realization}.

If every block of $\mathcal P_{\mathrm f}$ is a singleton, choose
any three distinct indices $a,b,c$ and a diagonal $D$ with distinct
entries. Instead use
\begin{equation}\label{eq:singleton-refinement-pencil}
 I_n,\quad D,\quad E_{cc}+s(J_{\mathcal P_{\mathrm c}}-I_n),
 \quad E_{kk}\ (k\notin\{a,b,c\}).
\end{equation}
The $n$ special matrices are independent: restriction of a dependence
to coordinates $a,b$ first makes the coefficients of $I_n,D$ zero,
and all remaining coefficients then vanish. Hence they span the
diagonal matrices, so their quadrics are base-point-free.

The properness argument at the start of the proof of
Theorem~\ref{thm:specialization} now gives geometric generic
base-point-freeness; linear independence follows in both fibers
from the height argument after \eqref{eq:BPfree}.

It remains to identify the blocks. Since $I_n$ is among the
matrices, the common centralizer is computed using $M_0=I_n$.
A matrix commuting with $D$ is diagonal. Such a matrix commutes
with the third matrix precisely when its diagonal entries agree
along every nonzero off-diagonal entry of that matrix; the
$E_{kk}$ impose no further condition. In
\eqref{eq:refinement-pencil}, the nonzero off-diagonal entries
join exactly the indices in each fine block at $s=0$. Over the
generic field, entries within a fine block are $1$, and those
between fine blocks inside the same coarse block are $s$.
They therefore join exactly each coarse block. In
\eqref{eq:singleton-refinement-pencil}, the special third matrix
is diagonal, while its generic off-diagonal entries are $s$
exactly within the coarse blocks. The primitive centralizer
idempotents are consequently the coordinate projectors prescribed
in the statement. Theorem~\ref{thm:centralizer} identifies these
with the canonical blocks.
\end{proof}

% END Specialization.tex

% BEGIN Examples.tex
\section{Four-Dimensional Examples and a Specialization Jump}
\label{sec:examples}

The realization theorem supplies every possible block partition.  We now
give small presentations in dimension four and compare their fixed
algebras.  These examples also exhibit a distinction that the abstract
ozone group does not detect.

Throughout this section, $\kk$ is an algebraically closed field of
characteristic zero.  Write $E_{ij}$ for the standard matrix units,
$S_{ij}=E_{ij}+E_{ji}$, $J_d$ for the all-ones $d\times d$ matrix, and
$D=\operatorname{diag}(1,2,3,4)$.  For four symmetric matrices
$\mathbf M=(M_1,M_2,M_3,M_4)$, let $A(\mathbf M)$ have degree-one
generators $x_1,\ldots,x_4$ and central degree-two generators
$y_1,\ldots,y_4$, with relations
\[
 x_ix_j+x_jx_i=2\sum_{a=1}^4(M_a)_{ij}y_a.
\]
Thus the Gram matrix is $M(\mathbf y)=\sum_a y_aM_a$.

\begin{proposition}\label{prop:four-dimensional-examples}
Over an algebraically closed field $\kk$ of characteristic zero,
consider the following five presentations:
\[
\begin{array}{c|l}
 \pi&\mathbf M_\pi\\ \hline
 (4)&(I_4,D,J_4,E_{44})\\
 (3,1)&(I_4,D,J_3\oplus0,E_{44})\\
 (2,2)&(I_4,D,S_{12}+S_{34},E_{11})\\
 (2,1,1)&(I_4,D,S_{12},E_{33})\\
 (1,1,1,1)&(E_{11},E_{22},E_{33},E_{44}).
\end{array}
\]
For each partition $\pi$, the matrices in $\mathbf M_\pi$ are
linearly independent and their quadric system is base-point-free.
The algebra $A_\pi=A(\mathbf M_\pi)$ is therefore a regular graded
Clifford algebra, with canonical block dimensions $\pi$,
$Z(A_\pi)=R=\kk[y_1,y_2,y_3,y_4]$, and $\PIdeg(A_\pi)=4$.
Its ozone group $G_\pi=\Oz(A_\pi)$ and fixed algebra have the
properties in Table~\ref{tab:four-dimensional-examples}.  Here $C_2$
denotes the cyclic group of order two, and $\omega_i$ denotes the
volume of the $i$th block as in \eqref{eq:block-volumes}.
\end{proposition}

\begin{table}[ht]
\centering
\caption{Fixed algebras for all block partitions in dimension four.}
\label{tab:four-dimensional-examples}
\renewcommand{\arraystretch}{1.15}
\begin{tabular}{c c c c c}
\hline
$\pi$ & $G_\pi$ & $\rank_R A_\pi^{G_\pi}$
 & $\PIdeg(A_\pi^{G_\pi})$ & $Z(A_\pi^{G_\pi})$\\
\hline
$(4)$ & $C_2$ & $8$ & $2$ & $R[\omega_1]$\\
$(3,1)$ & $C_2^2$ & $4$ & $2$ & $R$\\
$(2,2)$ & $C_2^2$ & $4$ & $1$ & $R[\omega_1,\omega_2]$\\
$(2,1,1)$ & $C_2^3$ & $2$ & $1$ & $R[\omega_1]$\\
$(1,1,1,1)$ & $C_2^4$ & $1$ & $1$ & $R$\\
\hline
\end{tabular}
\end{table}

\begin{proof}
In each of the first four rows, a linear dependence between the
matrices has zero coefficient on the third matrix, by inspecting an
off-diagonal entry.  The remaining three diagonal matrices are
independent, since $D$ has distinct entries on the three coordinates
other than the support of the indicated matrix unit.  Independence
in the last row is immediate.

For the first two rows, a common zero of the four quadrics has
$z_4=0$.  Its remaining coordinates $a,b,c$ satisfy
\[
 a^2+b^2+c^2=0,\ 
 a^2+2b^2+3c^2=0,\  (a+b+c)^2=0.
\]
The last equation gives $c=-a-b$.  Substitution into the first two
gives $a^2+ab+b^2=0$ and $b(2a+b)=0$.  If $b=0$, then $a=0$;
if $b=-2a$, then $3a^2=0$.  In either case all coordinates vanish.
For the third row, the last quadric gives $z_1=0$ and the third then
gives $z_3z_4=0$.  Whichever of $z_3,z_4$ vanishes, the first two
quadrics reduce to two equations in two squared coordinates with
distinct diagonal coefficients, so both coordinates vanish.  For
the fourth row the same argument starts with $z_3=0$ and
$z_1z_2=0$.  The coordinate squares in the last row have no nonzero
common zero.  Thus all five systems are base-point-free, and the
regularity assertion follows from the base-point-free criterion
\cite[Theorem~1.1]{CV10}.

For the first four rows choose $M_0=I_4$ in
Theorem~\ref{thm:centralizer}.  A matrix commuting with $D$ is
diagonal.  Commutation with the third matrix says that its diagonal
entries agree exactly along the edges of, respectively, the complete
graph on four vertices, the complete graph on the first three
vertices, the two edges $12$ and $34$, or the single edge $12$.
The remaining matrix unit imposes no further condition.  The
primitive idempotents of the common centralizer are therefore the
coordinate projections onto the indicated blocks.  In the last row,
the matrices span all diagonal matrices, and the primitive
idempotents are the individual coordinate projections.  This proves
the asserted canonical block dimensions directly; their general
realizability was established in Theorem~\ref{thm:realization}.

Theorem~\ref{thm:ozone} now gives the groups, and the Clifford center
description gives $Z(A_\pi)=R$.  The PBW rank over $R$ is $16$,
so $\PIdeg(A_\pi)=4$.  Proposition~\ref{prop:fixed-parity} and
Theorems~\ref{thm:fixed-center} and \ref{thm:fixed-degree} give the
remaining entries of the table.
\end{proof}

The partition $(1,1,1,1)$ gives the negative skew polynomial ring;
it lies in the skew polynomial setting already treated in
\cite{CGWZ25}.  The two middle partitions $(3,1)$ and $(2,2)$ have
the same abstract ozone group and the same central rank $16$.
Nevertheless, their fixed algebras have PI degrees $2$ and $1$,
respectively.  Moreover, the fraction fields of their fixed centers
have degrees $1$ and $4$ over $\Frac(R)$.  Thus the block dimensions
carry information not recoverable from the ozone group alone.

\subsection{A Flat Family with an Enlarged Special-Fiber Group}

Let $\lambda$ be an indeterminate, put
\[
 a_\lambda=(1,1,1,\lambda)^{\mathsf t},\ 
 M_\lambda(s,t,u,v)=sI_4+tD+u a_\lambda a_\lambda^{\mathsf t}
                       +vE_{44},
\]
and let $\mathcal A$ be the Clifford algebra over
$\kk[\lambda,s,t,u,v]$ with Gram matrix $M_\lambda$.
The variables $s,t,u,v$ have degree two, the generators
$x_1,\ldots,x_4$ have degree one, and $\lambda$ has degree zero.
For $\alpha\in\kk$, write
$A_\alpha=\mathcal A/(\lambda-\alpha)\mathcal A$ and identify
$R=\kk[s,t,u,v]$ with its central coefficient subalgebra.

\begin{proposition}\label{prop:ozone-specialization}
Let $\kk$ be algebraically closed of characteristic zero and let
$\mathcal A$ and $A_\alpha$ be the Clifford family and its fibers
defined above.  Then $\mathcal A$ is flat over $\kk[\lambda]$,
and every $A_\alpha$ is a regular graded Clifford algebra with
$Z(A_\alpha)=R$ and $\PIdeg(A_\alpha)=4$.
For $\alpha\ne0$, its only nonidentity ozone automorphism is
the global sign $p(x_i)=-x_i$.  At $\alpha=0$, the ozone group
is generated by $p$ and the sign
\[
 h(x_1)=-x_1,\quad h(x_2)=-x_2,\quad
 h(x_3)=-x_3,\quad h(x_4)=x_4.
\]
In particular,
\[
\begin{array}{c|c|c|c}
 &\Oz(A_\alpha)&\rank_R A_\alpha^{\Oz(A_\alpha)}
    &Z(A_\alpha^{\Oz(A_\alpha)})\\ \hline
 \alpha\ne0&C_2&8&R[\Omega_\alpha]\\
 \alpha=0&C_2^2&4&R,
\end{array}
\]
where
\[
 \Omega_\alpha=\frac1{4!}\sum_{\sigma\in S_4}
    \operatorname{sgn}(\sigma)
    x_{\sigma(1)}x_{\sigma(2)}x_{\sigma(3)}x_{\sigma(4)},
 \ 
 \Omega_\alpha^2=\det M_\alpha.
\]
Both fixed algebras have PI degree $2$.

Let $\Pi=\langle p\rangle$ act on the entire family.  Then
\begin{equation}\label{eq:ozone-specialization-strict}
 \mathcal A^\Pi/\lambda\mathcal A^\Pi
   \cong A_0^\Pi\supsetneq A_0^{\Oz(A_0)}.
\end{equation}
Thus specializing the generic fixed algebra for the constant parity
group does not give the fixed algebra for the full ozone group of
the special fiber.
\end{proposition}

\begin{proof}
The Clifford PBW theorem gives a basis of $\mathcal A$ over
$\kk[\lambda,s,t,u,v]$ consisting of the sixteen ordered
squarefree monomials in the $x_i$.  Hence $\mathcal A$ is free,
in particular flat, over $\kk[\lambda]$.

For every $\alpha$, the four coefficient matrices
$I_4,D,a_\alpha a_\alpha^{\mathsf t},E_{44}$ are independent:
an off-diagonal entry among the first three coordinates eliminates
the coefficient of the third matrix, after which the remaining
diagonal matrices are independent.  A common zero of their quadrics
has $z_4=0$ and satisfies the three equations displayed in the proof
of Proposition~\ref{prop:four-dimensional-examples}.  The same
calculation proves base-point-freeness independently of $\alpha$.
The regularity criterion \cite[Theorem~1.1]{CV10} therefore applies
to every fiber.  The center and PI degree follow as in that
proposition.

For completeness, the group calculation can be read directly from
the defining matrices.  By Theorem~\ref{thm:ozone}, the full ozone
group is their simultaneous isometry group, since the dimension is
even.  If $P$ preserves $I_4$, then $P^{\mathsf t}=P^{-1}$;
if it also preserves $D$, then $DP=PD$.  The distinct diagonal
entries of $D$ give
$P=\operatorname{diag}(\varepsilon_1,\ldots,\varepsilon_4)$
with $\varepsilon_i\in\{1,-1\}$.  Preservation of
$a_\alpha a_\alpha^{\mathsf t}$ is now equivalent to
\[
 \varepsilon_1=\varepsilon_2=\varepsilon_3,
 \  \alpha(\varepsilon_1-\varepsilon_4)=0.
\]
Consequently the canonical block partition is $(4)$ when
$\alpha\ne0$, and $(3,1)$ when $\alpha=0$.  This proves the
group assertions.  The fixed-center and PI-degree assertions follow
from Theorems~\ref{thm:fixed-center} and \ref{thm:fixed-degree}.
In the special fiber one can also read the fixed algebra from PBW:
\[
 A_0^{\Oz(A_0)}
   =R\oplus R x_1x_2\oplus R x_1x_3\oplus R x_2x_3.
\]

Finally, $\mathcal A^\Pi$ has the even squarefree PBW monomials
as a basis over $\kk[\lambda,s,t,u,v]$.  Specialization of this
basis gives the isomorphism in
\eqref{eq:ozone-specialization-strict}.  The monomial $x_1x_4$
is fixed by $p$ but satisfies $h(x_1x_4)=-x_1x_4$.
It is nonzero by PBW, proving strictness.  The same phenomenon is
visible in the center: $\Omega_0\ne0$ belongs to $Z(A_0^\Pi)$,
whereas $h(\Omega_0)=-\Omega_0$, so it does not belong to the
full ozone fixed algebra.
\end{proof}

The strict inclusion in \eqref{eq:ozone-specialization-strict}
comes from the enlarged group at the special fiber.  Invariants
for the fixed group $\Pi$ do commute with this specialization,
as the PBW argument proves.  What changes is the additional
condition imposed by the full special-fiber ozone group.

% END Examples.tex

% BEGIN Skew.tex
\section{Scalar-Twist Graded Skew Clifford Algebras}\label{sec:scalar-skew}

We now apply the intrinsic block decomposition to a family of graded
skew Clifford algebras obtained by Zhang twists
\cite{Zhang96,NV15}. The odd-order center and ozone-group calculations
are consequences of the Ore-extension lemma
\cite[Lemma~1.14]{CGWZ25} and Theorem~\ref{thm:ozone}.
The additional calculation treats the even-order parameters, where a
power of the scalar automorphism is parity and becomes inner in the
quotient division algebra. We calculate its affine intertwiner modules
and retain these coefficients in the full center, then determine the
fixed algebras and their affine centers. We state both cases together
so that the dependence on the Clifford blocks can be read uniformly.

Let $B$ be an ordinary quadratic AS-regular graded Clifford algebra of even global dimension $n\geq2$, generated in degree one, and let $R=\kk[y_1,\ldots,y_n]$, with $\deg y_i=2$, be its standard central polynomial subalgebra. For $q\in\kk^\times$, define
\begin{equation}\label{eq:scalar-skew-definition}
 \sigma_q(b)=q^d b\quad(b\in B_d),\ 
 A_q=B[z;\sigma_q],\  \deg z=1.
\end{equation}
Thus $zx=qxz$ for $x\in B_1$. Throughout this section, a Veronese subalgebra retains the original degrees:
\[
 B^{(h)}=\bigoplus_{d\geq0}B_{hd}.
\]

\begin{proposition}\label{prop:scalar-skew-pi}
Let $\kk$ be an algebraically closed field of characteristic zero.
Let $n\geq2$ be even, and let $B$ be an ordinary quadratic AS-regular
graded Clifford algebra of global dimension $n$ generated in degree one.
Let its standard polynomial subalgebra be
\[
 R=\kk[y_1,\ldots,y_n]\subseteq Z(B),\qquad \deg y_i=2.
\]
For $q\in\kk^\times$, define $A_q$ by
\eqref{eq:scalar-skew-definition}. Then $A_q$ is a noetherian AS-regular
graded skew Clifford domain of global dimension $n+1$. It is PI if and
only if $q$ is a root of unity. In that case $A_q$ is finite over its center.
\end{proposition}
\begin{proof}
First adjoin a degree-one generator $w$ to $B$ with $wx=-xw$ for $x\in B_1$. The resulting ordinary graded Clifford algebra $C$ has the block extension of the matrix system of $B$, together with the final coordinate square. Its quadric system has no base point: the final square forces the new coordinate to vanish, and the remaining equations are the base-point-free system of $B$. The ordinary Clifford regularity criterion \cite[Theorem~1.1]{CV10} makes $C$ a noetherian AS-regular domain of dimension $n+1$.

Let $\tau$ fix $B$ and take $w$ to $-q^{-1}w$. This is a graded automorphism of $C$. In its Zhang twist, $x*w=-q^{-1}xw$ and $w*x=-xw$, so $w*x=q(x*w)$. The products within $B$ are unchanged. Thus $C^\tau\cong A_q$, and regularity is preserved by the graded twist \cite{Zhang96}. In the graded skew Clifford convention of \cite{CV10,CV14}, the presentation has $\mu_{ij}=1$ within the $B$-block and $\mu_{i,n+1}=-q^{-1}$. The degree-two sequence $y_1,\ldots,y_n,z^2$ is normalizing: $zy_i=q^2y_i z$ and $z^2x=q^2xz^2$. The Clifford PBW basis and the Ore basis give the required module basis over this normalizing subalgebra. This is a block-scalar instance of the twist construction studied in \cite{NV15}.

If $A_q$ is PI, its central quotient is a finite-dimensional division algebra \cite[Chapter~13]{MR01}. In that quotient, $zy_1=q^2y_1z$ and both factors are invertible. Taking determinants of their left-multiplication operators gives $(q^2)^m=1$, where $m$ is the dimension of the quotient over its center. Hence $q$ is a root of unity.

Conversely, put $t=\operatorname{ord}(q^2)<\infty$ and
\begin{equation}\label{eq:scalar-skew-base}
 \mathcal R_t=R\cap B^{(2t)}=\bigoplus_{d\geq0}R_{2td},\ 
 P_t=\mathcal R_t[z^{2t}].
\end{equation}
The ring $P_t$ is central in $A_q$. Each $y_i$ is integral over $\mathcal R_t$, since $y_i^t\in \mathcal R_t$, so $R$ is finite over $\mathcal R_t$. The Clifford PBW basis makes $B$ finite over $R$, and the Ore powers reduce modulo $2t$. Thus $A_q$ is finite over $P_t$, proving the assertions.
\end{proof}

We fix notation for the block calculation. Let
\[
 B_1=V_1\mathbin{\perp}\cdots\mathbin{\perp}V_r,\ 
 d_i=\dim V_i,\  I_0=\{i:d_i\text{ is even}\},\quad e=|I_0|,
\]
be the intrinsic decomposition of Theorem~\ref{thm:centralizer}, and put
\begin{equation}\label{eq:scalar-skew-block-signs}
 \begin{gathered}
 \mathbf p_*=(d_i\bmod2)_{i=1}^r,\  \chi(h)=\det(h),\\
 H=\{h_{\boldsymbol\varepsilon}:h_{\boldsymbol\varepsilon}|_{V_i}
       =\varepsilon_i\operatorname{id}_{V_i},\ \varepsilon_i\in\{1,-1\}\}.
 \end{gathered}
\end{equation}
Since $n$ is even, Theorem~\ref{thm:ozone} gives $\Oz(B)=H\cong C_2^r$. For $\mathbf p\in\mathbb F_2^r$, let $B_{\mathbf p}$ be the $R$-span of the squarefree PBW monomials having block-parity vector $\mathbf p$, and set
\[
 B_{\mathbf p,t}=B_{\mathbf p}\cap B^{(2t)}.
\]
In particular, $B_{\mathbf0}=B^H$.

Choose the block volumes $\omega_i$ as in \eqref{eq:block-volumes}, and let $\Omega$ be the full Clifford volume, normalized by its leading PBW coefficient. Lemma~\ref{lem:PBW-center} gives
\begin{equation}\label{eq:scalar-skew-volume}
 \Omega x=-x\Omega\quad(x\in B_1),\ 
 \Omega^2=\Delta\in R\setminus\{0\},\ 
 Z(B)=R,\quad Z(B_{\mathrm{ev}})=R\oplus R\Omega,
\end{equation}
where $B_{\mathrm{ev}}=\bigoplus_{d\geq0}B_{2d}$. For finite $t$, define
\begin{equation}\label{eq:scalar-skew-E}
 L_t=(R\Omega)\cap B^{(2t)},\  E_t=\mathcal R_t\oplus L_t,
 \  Z_0=R[\omega_i:i\in I_0],\  Z_{0,t}=Z_0\cap B^{(2t)}.
\end{equation}
If $\mathbf p_*\ne\mathbf0$, also put
\begin{equation}\label{eq:scalar-skew-odd-volume}
 w=\prod_{d_i\text{ odd}}\omega_i,\  W_t=(Z_0w)\cap B^{(2t)},
\end{equation}
with products in block order. These coefficient modules need not be free over $\mathcal R_t$.
Their generators can be read off from degrees.  If $b\in B$ is
homogeneous of even degree $2d$ and $0\leq j<t$ satisfies
$j\equiv-d\pmod t$, then
\begin{equation}\label{eq:Veronese-generators}
 (Rb)\cap B^{(2t)}
   =\sum_{\substack{\alpha\in\NN^n\\|\alpha|=j}}
        \mathcal R_t\,y_1^{\alpha_1}\cdots y_n^{\alpha_n}b.
\end{equation}
Indeed, every coefficient monomial of degree $j+kt$ in the $y_i$
has a factor of degree $j$, and its remaining factor belongs to
$\mathcal R_t$.  Applying this to the PBW monomials and volume
products makes all the modules below finitely generated explicitly.

The distinction from the non-inner-power Ore lemma can be made explicit.
Suppose first that $q$ has odd order $t$. For $1\leq j<t$,
$\sigma_q^j(y_i)=q^{2j}y_i\ne y_i$. Thus no such power is inner,
even in the quotient division algebra, since inner automorphisms fix
its center. Lemma~1.14 of \cite{CGWZ25} gives
\[
 Z(A_q)=\mathcal R_t[z^t].
\]
Its ozone-group description, together with Theorem~\ref{thm:ozone},
gives the odd-order case below. For $q=1$, this is also the polynomial
extension case of \cite[Lemma~1.12]{CGWZ25}.
If $q$ has even order $2t$, however, $\sigma_q^t$ is parity and
\[
 \sigma_q^t(x)=-x=\Omega x\Omega^{-1}\qquad(x\in B_1)
\]
in the quotient division algebra. The corresponding intertwining
coefficients need not vanish; they form $L_t$ in the affine algebra
and give the extra $L_tT$ terms in the center. This is the case beyond
that Ore lemma addressed by the direct calculation below.
The boundary value $q=-1$ has $t=1$: then $A_{-1}$ is an ordinary
graded Clifford algebra with one extra one-dimensional block, so the
formulas agree with the ordinary classification. The fixed-algebra,
affine fixed-center and degree formulas are included for all orders.

\begin{theorem}\label{thm:scalar-skew-ozone}
Let $\kk$ be an algebraically closed field of characteristic zero. Let $B$ be an ordinary quadratic AS-regular graded Clifford algebra of even global dimension $n\geq2$, generated in degree one, with standard central polynomial subalgebra $R=\kk[y_1,\ldots,y_n]$, $\deg y_i=2$. Let $V_1,\ldots,V_r$ be its intrinsic orthogonal blocks, and define $d_i,e,\mathbf p_*,H,\chi$, the parity modules $B_{\mathbf p,t}$, and the volume modules $L_t,E_t,Z_{0,t},W_t$ as above. Let $q\in\kk^\times$ be a root of unity, set
\[
 A=A_q=B[z;\sigma_q],\ 
 t=\operatorname{ord}(q^2),\quad \epsilon_q=q^t\in\{1,-1\},\ 
 T=z^t,\quad U=T^2,
\]
where $\sigma_q(b)=q^d b$ for $b\in B_d$. Then the following hold.
\begin{enumerate}
\item The complete center is
\begin{equation}\label{eq:scalar-skew-center}
 Z(A)=E_t[T]^{\langle\theta\rangle},\ 
 \theta|_{\mathcal R_t}=1,\quad\theta|_{L_t}=-1,\quad\theta(T)=\epsilon_q T.
\end{equation}
Equivalently,
\[
 Z(A)=
 \begin{cases}
  \mathcal R_t[T],&\epsilon_q=1,\\
  \mathcal R_t[U]\oplus L_tT\,\mathcal R_t[U],&\epsilon_q=-1.
 \end{cases}
\]
\item Every center-fixing automorphism is represented by
\begin{equation}\label{eq:scalar-skew-group}
 \begin{gathered}
 g_{c,h,\beta}|_{B_1}=ch,\qquad g_{c,h,\beta}(z)=\beta z,\\
 c\in\mu_{2t},\qquad h\in H,\qquad \beta\in\kk^\times,\\
 \beta^t=\begin{cases}1&\epsilon_q=1,\\ \chi(h)&\epsilon_q=-1.\end{cases}
 \end{gathered}
\end{equation}
Two such triples give the same automorphism precisely when they differ by
$(c,h,\beta)\sim(-c,-h,\beta)$. In particular,
\begin{equation}\label{eq:scalar-skew-group-type}
 \Oz(A)\cong
 \begin{cases}
 C_{2t}\times C_t\times C_2^{r-1},&\epsilon_q=1\text{ or }\mathbf p_*=\mathbf0,\\
 C_{2t}\times C_{2t}\times C_2^{r-2},&\epsilon_q=-1\text{ and }\mathbf p_*\ne\mathbf0,
 \end{cases}
 \  |\Oz(A)|=2^rt^2.
\end{equation}
In the second case $r\geq2$.
\item The fixed algebra $\mathcal I_q=A^{\Oz(A)}$ and its complete center are
\begin{equation}\label{eq:scalar-skew-fixed}
 \begin{aligned}
 \mathcal I_q&=
 \begin{cases}
 B_{\mathbf0,t}[T],&\epsilon_q=1\text{ or }\mathbf p_*=\mathbf0,\\
 B_{\mathbf0,t}[U]\oplus B_{\mathbf p_*,t}T\,\mathcal R_t[U],
       &\epsilon_q=-1\text{ and }\mathbf p_*\ne\mathbf0,
 \end{cases}\\
 Z(\mathcal I_q)&=
 \begin{cases}
 Z_{0,t}[T],&\epsilon_q=1\text{ or }\mathbf p_*=\mathbf0,\\
 Z_{0,t}[U]\oplus W_tT\,\mathcal R_t[U],
       &\epsilon_q=-1\text{ and }\mathbf p_*\ne\mathbf0.
 \end{cases}
 \end{aligned}
\end{equation}
All sums and products are inside $A$; expressions involving coefficient modules denote their $\mathcal R_t[U]$-spans. The element $T$ commutes with every coefficient displayed above. Moreover,
\begin{equation}\label{eq:scalar-skew-degrees}
 \PIdeg(A)=2^{n/2}t,\ 
 \PIdeg(\mathcal I_q)=2^{(n-r-e)/2},\ 
 [\Frac Z(\mathcal I_q):\Frac Z(A)]=2^e.
\end{equation}
\end{enumerate}
\end{theorem}
\begin{proof}
First write a central element in Ore normal form as $\sum_jb_jz^j$. For a nonzero coefficient, commutation with $y_1$ gives $q^{2j}=1$, so $j=tk$. Commutation with $B_1$ now requires $b_jx=\epsilon_q^kxb_j$. For $\epsilon_q^k=1$, this says $b_j\in R$. For $\epsilon_q^k=-1$, the element $b_j\Omega^{-1}$ is central in $B\otimes_R\Frac R$, so $b_j\in(\Frac R)\Omega$. Its leading PBW coefficient gives $b_j\in R\Omega$. Commutation with $z$ further requires $\sigma_q(b_j)=b_j$. Every coefficient considered has even degree. If $\epsilon_q=-1$, $q$ has order $2t$; if $\epsilon_q=1$, it has odd order $t$. In either case this last condition means that the coefficient degree is divisible by $2t$. We obtain \eqref{eq:scalar-skew-center}, including its converse. The module $L_t$ is nonzero, since $y_1^\ell\Omega\in L_t$ whenever $\ell\geq0$ and $n+2\ell$ is divisible by $2t$.

Give $A$ the free bigrading $\deg B_1=(1,0)$ and $\deg z=(0,1)$. Proposition~\ref{prop:scalar-skew-pi} and \cite[Lemma~1.9(3)]{CGWZ25} imply that every $\phi\in\Oz(A)$ preserves this bigrading. Hence $\phi|_B=\phi_B$ is a graded automorphism and $\phi(z)=\beta z$. The map $\phi_B$ preserves $Z(B)=R$ and fixes $\mathcal R_t\subseteq Z(A)$ pointwise.

The restriction to $R$ can be determined directly. Since $y_i^t\in \mathcal R_t$ is fixed, the factorization of $X^t-y_i^t$ in the commutative domain $R$ gives $\phi_B(y_i)=\zeta_i y_i$ for some $\zeta_i\in\mu_t$. For $t>1$, fixing $y_i^{t-1}y_j\in \mathcal R_t$ gives $\zeta_i^{t-1}\zeta_j=1$, hence all $\zeta_i$ coincide; for $t=1$ they are all one. Choose $c\in\mu_{2t}$ with $c^2=\zeta_i$. Removing the homothety $b\mapsto c^{\deg b}b$ leaves an element $h$ of $\Oz(B)=H$. The two possible square roots give exactly the equivalence $(c,h)\sim(-c,-h)$.

If $\epsilon_q=1$, the central element $T$ forces $\beta^t=1$. If $\epsilon_q=-1$, choose a homogeneous $0\ne b_\Omega\in L_t$. Its degree is divisible by $2t$, so $\phi_B(b_\Omega)=\chi(h)b_\Omega$; here a block sign takes the full volume to its determinant times that volume. The element $b_\Omega T$ is central, and thus $\beta^t=\chi(h)$. Conversely, every map in \eqref{eq:scalar-skew-group} preserves the defining relations and fixes the center just computed. This proves the full exhaustion and the group order.

For the abstract group type, the global sign $-\operatorname{id}_{B_1}$ is one basis element of the elementary abelian group $H$, and it has determinant one because $n$ is even. If $\chi$ is trivial, or $\epsilon_q=1$, quotienting its redundant
coordinate in \eqref{eq:scalar-skew-group} leaves
\[
 C_{2t}\times C_t\times C_2^{r-1}.
\]
If $\chi$ is nontrivial and $\epsilon_q=-1$, choose a further basis element of determinant $-1$. Its coordinate and $\beta$ combine into a cyclic group of order $2t$; quotienting the global-sign coordinate gives the second group in \eqref{eq:scalar-skew-group-type}. There are an even, nonzero number of odd blocks in this case, so $r\geq2$.

To compute invariants, the subgroup $\mu_{2t}$ acting on $B$ forces its coefficient degrees to be divisible by $2t$. The subgroup $\mu_t$ acting on $z$ forces the Ore exponent to be $tk$. A block sign then multiplies a term in $B_{\mathbf p,t}T^k$ by its character with exponent vector $\mathbf p$ when $\epsilon_q=1$, and by the character with exponent vector $\mathbf p+k\mathbf p_*$ when $\epsilon_q=-1$. Since the block signs vary independently, invariance requires $\mathbf p=\mathbf0$ in the first case and $\mathbf p=(k\bmod2)\mathbf p_*$ in the second. This proves the fixed-algebra formula. Also, $T$ acts as $\sigma_q^t$ on coefficients of degree divisible by $2t$, hence commutes with them.

We next compute its center. An element of $B$ commuting with $B_{\mathbf0,t}$ commutes with all of $B_{\mathbf0}$: for an even homogeneous $b\in B_{\mathbf0}$, a suitable exponent $\ell\geq0$ gives $y_1^\ell b\in B_{\mathbf0,t}$, and cancellation gives the assertion. Theorem~\ref{thm:fixed-center} identifies the centralizer of $B_{\mathbf0}$ within itself as $Z_0$. If $\mathbf p_*\ne\mathbf0$, the product $w$ in \eqref{eq:scalar-skew-odd-volume} centralizes $B_{\mathbf0}$. Over $\Frac R$, multiplication by $w$ identifies the parity component $B_{\mathbf0}\otimes_R\Frac R$ with $B_{\mathbf p_*}\otimes_R\Frac R$. Indeed, the volume of each odd-dimensional block is invertible and changes its Clifford parity. The centralizer in this latter component is consequently $(Z_0\otimes_R\Frac R)w$.

The unitriangular antisymmetrized PBW basis used in Theorem~\ref{thm:fixed-center} shows that its intersection with $B_{\mathbf p_*}$ is exactly $Z_0w$: the distinct products of even block volumes, followed by $w$, are distinct elements of that basis. Thus no denominator is introduced in the affine intersection. The elements of both $Z_0$ and $Z_0w$ commute with $B_{\mathbf p_*}$ as well, as follows after localization from $B_{\mathbf p_*}=wB_{\mathbf0}$ and then by cancellation in $B$. Applying these facts to each Ore coefficient proves the center formula in \eqref{eq:scalar-skew-fixed}.

It remains to compute ranks; no freeness of the Veronese coefficient modules is needed. Each of the $t$ degree-residue components of $R$ has rank one over $\mathcal R_t$. Indeed, write $R^{[j]}$ for the component whose degree in the variables $y_i$ is congruent to $j$ modulo $t$, with $0\leq j<t$. It contains $y_1^j$. If $j>0$ and $f\in R^{[j]}$, then
\[
 \frac{f}{y_1^j}=\frac{f y_1^{t-j}}{y_1^t}\in\Frac \mathcal R_t;
\]
the case $j=0$ is immediate. Thus $R^{[j]}\otimes_{\mathcal R_t}\Frac \mathcal R_t$ is the one-dimensional line generated by $y_1^j$, and $\rank_{\mathcal R_t}R=t$.

Put $P_t=\mathcal R_t[U]$.  Combining $\rank_{\mathcal R_t}R=t$
with the $2^n$ Clifford PBW monomials and the $2t$ Ore residues gives
\[
 \rank_{P_t}A=2^{n+1}t^2.
\]
The center formula gives $\rank_{P_t}Z(A)=2$, because $L_t$ has $\mathcal R_t$-rank one. Hence $\rank_{Z(A)}A=2^nt^2$.

For any fixed block-parity vector $\mathbf p$, the module $B_{\mathbf p}$ has $2^{n-r}$ squarefree PBW monomials. If $\sum_i p_i$ is even, each such monomial has even degree, and its coefficient must lie in one specified degree-residue component of $R$ to enter $B^{(2t)}$. Consequently
\[
 \rank_{\mathcal R_t}B_{\mathbf p,t}=2^{n-r}.
\]
Both $\mathbf p=\mathbf0$ and $\mathbf p=\mathbf p_*$ have even total parity. The two $T$-residues in \eqref{eq:scalar-skew-fixed} therefore give $\rank_{P_t}\mathcal I_q=2^{n-r+1}$. Similarly, $Z_0$ has the $2^e$ products of even block volumes as an $R$-basis. All these products have even degree, as does $w$, so
\[
 \rank_{\mathcal R_t}Z_{0,t}=2^e,\ 
 \rank_{\mathcal R_t}W_t=2^e\quad(\mathbf p_*\ne\mathbf0),\ 
 \rank_{P_t}Z(\mathcal I_q)=2^{e+1}.
\]
The rank ratios yield \eqref{eq:scalar-skew-degrees}. All rings involved are domains finite over the noetherian central ring $P_t$, so these generic ranks compute the stated division-algebra degrees. The exponent $n-r-e$ is even and nonnegative: an even block contributes $d_i-2$, and an odd block contributes $d_i-1$.
\end{proof}

The normalizing subalgebra in this family is a skew polynomial ring,
in agreement with \cite[Theorem~2.4]{NV15}. The proof above displays
the additional affine coefficients arising from quotient-inner parity;
the odd-order center and ozone group are the consequences of
\cite[Lemma~1.14]{CGWZ25} identified before the theorem.

When every block is one dimensional, these algebras are skew polynomial rings, and the ozone formulas recover the known computations of \cite{CGWZ24,CGWZ25}. If $r<n$, then
\[
 |\Oz(A_q)|=2^rt^2<2^nt^2=\rank_{Z(A_q)}A_q,
\]
so the skew-polynomial characterization \cite[Theorem~F]{CGWZ25} shows that $A_q$ is not a skew polynomial ring. These examples remain inside the Zhang-twist class; the theorem does not classify all graded skew Clifford algebras.

\begin{corollary}\label{cor:scalar-skew-one-block}
Let $\kk$ be an algebraically closed field of characteristic zero. Let $B$ be an ordinary quadratic AS-regular graded Clifford algebra of even global dimension $n\geq4$, generated in degree one, whose intrinsic orthogonal decomposition has one block. For a root of unity $q\in\kk^\times$, put $t=\operatorname{ord}(q^2)$ and $A_q=B[z;\sigma_q]$, where $\sigma_q(b)=q^d b$ for $b\in B_d$. Then
\[
 \Oz(A_q)\cong C_{2t}\times C_t,\ 
 A_q^{\Oz(A_q)}=B^{(2t)}[z^t],\ 
 \PIdeg\bigl(A_q^{\Oz(A_q)}\bigr)=2^{n/2-1},
\]
and the extension from $\Frac Z(A_q)$ to the center field of its fixed algebra is quadratic. In particular its fixed algebra is noncommutative.
\end{corollary}
\begin{proof}
Here $r=e=1$ and $B_{\mathbf0,t}=B^{(2t)}$, so the assertions follow from Theorem~\ref{thm:scalar-skew-ozone}.
\end{proof}

\begin{example}\label{ex:scalar-skew-fourth-root}
Take the four-dimensional one-block algebra $B$ in the $(4)$ row of Proposition~\ref{prop:four-dimensional-examples}, and choose $\iota\in\kk$ with $\iota^2=-1$. For $A_\iota=B[z;\sigma_\iota]$, one has $t=2$, $\epsilon_\iota=-1$, and $\Omega\in B_4$. Thus $L_2=\mathcal R_2\Omega$ and
\[
 Z(A_\iota)\cong \mathcal R_2[u,v]/(v^2-\Delta u),\ 
 u\longmapsto z^4,\quad v\longmapsto\Omega z^2,
\]
where $\Delta=\Omega^2\in \mathcal R_2$. Its ozone group is $C_4\times C_2$, and $\PIdeg(A_\iota)=8$. The fixed algebra is $B^{(4)}[z^2]$, of PI degree $2$, with center
\[
 Z\bigl(A_\iota^{\Oz(A_\iota)}\bigr)
 \cong \mathcal R_2[\xi,T]/(\xi^2-\Delta),\ 
 \xi\longmapsto\Omega,\quad T\longmapsto z^2.
\]
This gives an explicit quadratic extension of center fields while a noncommutative Clifford algebra remains in the fixed ring.
\end{example}

% END Skew.tex

% BEGIN Closing.tex
\section{Scope and Further Questions}\label{sec:scope}

For ordinary regular graded Clifford algebras, the preceding
classification uses the common quadratic coefficient ring and is
effective in every dimension.  The primitive block dimensions determine
the ozone action, the PBW description of its invariants, the fixed
center and the fixed PI degree.  The center cover retains finer
information through the individual block determinants.  The
four-dimensional examples show why retaining this data is necessary.

The scalar skew extensions preserve enough of that structure for a
separate coefficient calculation.  A general graded skew Clifford
algebra has only a normalizing degree-two sequence, and its generated
subalgebra can itself be noncommutative; see \cite{CV10,CV14,NV15}.
Its center-fixing automorphisms therefore cannot be recovered simply
as simultaneous isometries over a central polynomial ring.
Extending the calculation beyond the twist family requires both
the center of this normalizing subalgebra and its interaction with
the degree-one generators.  Those calculations are not supplied by
the ordinary block theorem.

Two related questions remain.  One is to determine the dimensions
and irreducible components of the strata corresponding to a prescribed
block partition.  Theorem~\ref{thm:specialization} and
Corollary~\ref{cor:refinement-realization} describe the possible
refinements along one-parameter specializations, but do not determine
the global geometry of those strata.
Another is to determine how the singularities of the block determinant
divisors control the geometry of the center cover.  The origin fiber
in Theorem~\ref{thm:odd-cover} and the specialization in
Proposition~\ref{prop:ozone-specialization} provide explicit cases in
which this geometry changes.

% END References.tex

\end{document}